\documentclass[]{amsart}
\usepackage[Symbol]{upgreek}

\usepackage{amssymb}
\usepackage{enotez}
\usepackage{mathrsfs}
\usepackage{accents}
\usepackage{listliketab}
\usepackage{stmaryrd}

\usepackage[hidelinks]{hyperref}
\usepackage{etoolbox} % for \patchcmd

\numberwithin{equation}{section}

\newcommand{\bbold}{\mathbb}

\def\HLO{\Upl\Upo}

\def\R { {\bbold R} }
\def\Q { {\bbold Q} }
\def\Z { {\bbold Z} }

\def\N { {\bbold N} }
\def\T { {\bbold T} }

\def \ex{\operatorname{e}}

\renewcommand\epsilon{\varepsilon}

\def \d{\operatorname{d}}

\def \<{\langle}
\def \>{\rangle}

\def \supp {\operatorname{supp}}

\def \((  {(\!(}
\def \)) {)\!)}

\def \res{\operatorname{res}}

\DeclareMathSymbol{\precequ}{\mathrel}{symbols}{"16}
\DeclareMathSymbol{\succequ}{\mathrel}{symbols}{"17}

\newcommand{\claim}[2][\!\!]{\medskip\noindent {\sc Claim #1:} {\it #2}\medskip}

\newtheorem{theorem}{Theorem}[section]
\newtheorem{lemma}[theorem]{Lemma}
\newtheorem{prop}[theorem]{Proposition}
\newtheorem{cor}[theorem]{Corollary}
\newtheorem*{theoremUnnumbered}{Theorem}
\newtheorem*{propUnnumbered}{Proposition}
\newtheorem*{corUnnumbered}{Corollary}

\theoremstyle{definition}

\newtheorem{definition}[theorem]{Definition}

\theoremstyle{remark}
\newtheorem*{example}{Example}

\newtheorem{exampleNumbered}[theorem]{Example}

\newtheorem*{notation}{Notation}

\newtheorem*{remarks}{Remarks}
\newtheorem*{remark}{Remark}
\newtheorem*{question}{Question}

\newcommand{\abs}[1]{\lvert#1\rvert}

\def \id{\operatorname{id}}

\let\oldi\i
\let\oldj\j
\renewcommand\i{\relax\ifmmode{\boldsymbol{i}}\else\oldi\fi}
\renewcommand\j{\relax\ifmmode{\boldsymbol{j}}\else\oldj\fi}

\renewcommand\leq{\leqslant}
\renewcommand\geq{\geqslant}
\renewcommand\preceq{\preccurlyeq}

\renewcommand\le{\leq}
\renewcommand\ge{\geq}
\renewcommand\frak{\mathfrak}

\DeclareMathAlphabet{\mathbf}{OML}{cmm}{b}{it}

\DeclareFontFamily{U}{fsy}{}
\DeclareFontShape{U}{fsy}{m}{n}{<->s*[.9]psyr}{}
\DeclareSymbolFont{der@m}{U}{fsy}{m}{n}
\DeclareMathSymbol{\der}{\mathord}{der@m}{182}

\DeclareSymbolFont{der@m}{U}{fsy}{m}{n}
\DeclareMathSymbol{\derdelta}{\mathord}{der@m}{100}

\newcommand\Th{\operatorname{Th}}

\DeclareSymbolFont{imag@m}{OT1}{cmr}{m}{ui}
\DeclareMathSymbol{\imag}{\mathord}{imag@m}{105}

\DeclareFontFamily{OMS}{smallo}{}
\DeclareFontShape{OMS}{smallo}{m}{n}{<->s*[.65]cmsy10}{}
\DeclareSymbolFont{smallo@m}{OMS}{smallo}{m}{n}
\DeclareMathSymbol{\smallo}{\mathord}{smallo@m}{79}

\DeclareFontFamily{OMS}{largerdot}{}
\DeclareFontShape{OMS}{largerdot}{m}{n}{<->s*[.8]cmsy10}{}
\DeclareSymbolFont{largerdot@m}{OMS}{largerdot}{m}{n}
\DeclareMathSymbol{\largerdot}{\mathord}{largerdot@m}{15}

\newcommand\Aut{\operatorname{Aut}}

\DeclareMathSymbol{\llambda}{\mathord}{der@m}{108}
\DeclareMathSymbol{\rrho}{\mathord}{der@m}{114}

\def \Upl{\Uplambda}
\def \upo{\upomega}
\def \Upo{\Upomega}

\newcommand{\equationqed}[1]{\[\pushQED{\qed}#1 \qedhere\popQED\]\let\qed\relax}
\newcommand{\alignqed}[1]{\begin{align*}\pushQED{\qed} #1 \qedhere\popQED\end{align*}\let\qed\relax}

\def \dcl{\operatorname{dcl}}

\def \tp{\operatorname{tp}}
\def \St{\operatorname{S}}
\def \id{\operatorname{id}}

\def \No{\text{{\bf No}}}

\begin{document}
\title[Characterizing  the Surreals of Countable Length]{Characterizing the   Surreals of Countable Length}

\author[Aschenbrenner]{Matthias Aschenbrenner}
\address{Kurt G\"odel Research Center for Mathematical Logic\\
Universit\"at Wien\\
1090 Wien\\ Austria}
\email{matthias.aschenbrenner@univie.ac.at}

\author[Pynn-Coates]{Nigel Pynn-Coates}
\address{Kurt G\"odel Research Center for Mathematical Logic\\
Universit\"at Wien\\
1090 Wien\\ Austria}
\email{nigel.pynn-coates@univie.ac.at}

\date{December 2026.}

\begin{abstract}
We show that
up to isomorphism, Conway's ordered field  of surreal numbers of countable length equipped with
the derivation introduced by Berarducci and Mantova
is the only $\eta_1$-ordered differential field with constant field $\R$ which is 
elementarily
equivalent to the ordered differential field of transseries and   can be represented as
an increasing union of short ordered differential subfields. 
\end{abstract}
 
\maketitle

\section*{Introduction}

\noindent
Before we introduce the main protagonist of this paper, some terminology:
Let $S$ be an ordered set; throughout this paper, this means ``totally ordered set''.
Then~$S$ is called {\em short\/} if the cofinality and coinitiality of each ordered subset of~$S$ is countable.
(The prototypical example is the real line: the ordered set of real numbers.)
 Moreover, $S$ said to be {\em $\eta_1$}\/ (in the sense of Hausdorff) if for all countable subsets~$A$,~$B$ of~$S$ with 
$A<B$ (that is, $a<b$ for all $a\in A$, $b\in B$) there is a~$y\in S$ with~$A<y<B$. Each $\eta_1$-ordered set is
long (that is, not short). 
Finally, a sequence $(S_\rho)$ of subsets of $S$ indexed by the elements of
an  (unspecified) ordered set
is  {\it increasing}\/ if for all~$\rho\le\sigma$ we have $S_\rho\subseteq S_\sigma$.

The ordered field $\R$ embeds into each $\eta_1$-ordered real closed field.
In 1984, Esterle (see    \cite[Corollary~2.33]{DW}) proved that  up to isomorphism over~$\R$, there is  exactly one real closed   $\eta_1$-ordered field extension $\text{\bf R}$ of $\R$  which  can be represented
as a union $\text{\bf R}=\bigcup_\rho \text{\bf R}_\rho$ of an increasing   sequence~$(\text{\bf R}_\rho)$ of short ordered subfields of $\text{\bf R}$, each containing $\R$. Indeed, $\text{\bf R}$ may be identified
with the ordered field~$\No(\omega_1)$  
  of surreal numbers of countable length~\cite{C,G} introduced by Conway: he showed that~$\No(\omega_1)$ is a real closed   field extension of $\R$, and essentially by construction, $\No(\omega_1)$  is $\eta_1$; it is also known that
  $\No(\omega_1)$ is
 a union   of an increasing  sequence  of short real closed ordered subfields, each containing~$\R$.
(See Example~\ref{ex:No(omega1) fld} below.) 

As remarked by Gonshor~\cite[p.~103]{G}: ``The field of all surreals of countable length should be a
worthwhile object for further study.'' In this spirit, van den Dries and Ehrlich~\cite{vdDE} showed that 
$\No(\omega_1)$
equipped with a certain natural extension of the real exponential function $r\mapsto\ex^r\colon\R\to\R^>$ to an exponential function on~$\No(\omega_1)$, introduced by 
Gonshor in \cite[Chapter~10]{G} (following  suggestions by Kruskal),
 is an elementary extension of the ordered exponential field $\R_{\exp}$ of real numbers.
Surreal numbers have a double-headed nature: as numbers (encompassing both ordinal and real numbers) as well as representatives for (germs of) functions. 
Bolstering the latter point of view, Berarducci and Mantova  \cite{BM}  also defined a derivation~$\der_{\operatorname{BM}}$ on~$\No(\omega_1)$ with constant field $\R$ and $\der_{\operatorname{BM}}(\omega)=1$, which is compatible with Gonshor's
  exponential function: $\der_{\operatorname{BM}}(\exp f)=\der_{\operatorname{BM}}(f)\cdot\exp f$
  for $f\in \No(\omega_1)$. In fact, $\der_{\operatorname{BM}}$ is the ``simplest'' derivation on $\No(\omega_1)$
  subject to some natural conditions.
  
  Equip now $\No(\omega_1)$ with the derivation~$\der_{\operatorname{BM}}$.
  The resulting ordered differential field~$\No(\omega_1)$  is
  the main object of study of this paper. It has some remarkable properties: it is elementarily
  equivalent to \'Ecalle's ordered differential field $\T$ of (logarithmic-exponential) transseries~\cite{Ecalle}, and
  it is back-and-forth equivalent to every maximal Hardy field; in fact, assuming $\operatorname{CH}$ (the Continuum Hypothesis),
  $\No(\omega_1)$ is even {\it isomorphic}\/ to every maximal Hardy field~\cite{ADH1, ADH2}.
  In this paper we establish  a vestige of this last fact without $\operatorname{CH}$, by  
  proving the following analogue of Esterle's theorem
for the ordered differential field~$\No(\omega_1)$. In order to state it succinctly we define an ordered differential field~$K$ 
%with constant field~$C=\{c\in K:c'=0\}$ 
to be {\it moderate}\/ if  $K=\bigcup_\rho K_\rho$ for some increasing  sequence~$(K_\rho)$ of short ordered differential subfields of $K$. 
%each  containing~$C$. 

\begin{theoremUnnumbered}
Up to isomorphism, $\No(\omega_1)$ is the only moderate $\eta_1$-ordered differential field with constant field $\R$ which is  elementarily
equivalent to $\T$.
\end{theoremUnnumbered}

\noindent
Assuming $\operatorname{CH}$, every ordered differential field of size $\aleph_1$ with constant field $\R$  is moderate. (See Lemma~\ref{lem:trdeg aleph1}  below.) Hence
the   theorem above strengthens the parts of \cite[Corollaries~10.3, 10.4]{ADH2} which assume $\operatorname{CH}$.
Our   theorem   can also be viewed as a complement to the main result of~\cite{vdDE19},
which characterizes the class-sized absolutely homogeneous ordered differential fields with constant field~$\R$
which are elementarily equivalent to $\T$. Just like in loc.~cit., one may remark here that the derivation
$\der_{\operatorname{BM}}$ is   not the right one if one is  interested in equipping~$\No(\omega_1)$
with a natural notion of composition obeying the Chain Rule, akin to the composition of transseries, since it gives the ``wrong'' values when  infinite iterates of $\exp$ are evaluated at $\omega$. (See also \cite{ADH, BM19}.)
However, by our theorem:

\begin{corUnnumbered}
If~$\der$ is any derivation on~$\No(\omega_1)$ turning $\No(\omega_1)$ into a moderate
ordered differential field which has constant field $\R$ and is elementarily equivalent to~$\T$,  then
there is an automorphism~$\sigma$ of the field $\No(\omega_1)$  over $\R$ with
$\sigma\circ\der_{\operatorname{BM}}=\der\circ\sigma$. 
\end{corUnnumbered}

\noindent
For a study of the automorphism group of the field $\No(\omega_1)$ see \cite{KaKrSe}.

\subsection*{The role of constructibility}
The proof of Esterle's  characterization of the ordered field extension $\textbf{R}$ of~$\R$
 given in \cite{DW} uses  Kaplansky's uniqueness theorem for maximal
immediate extensions of valued fields of equicharacteristic zero. (See the remarks after the proof of Corollary~\ref{cor:Esterle RCF} below.)
However,   a suitable analogue of  Kaplansky's   theorem  is  not available in our differential setting: see \cite[Section~8]{ADH0}.
To get around this, for the proof of the theorem above we rely instead on results about relative differential closure for differential subfields of
$\No(\omega_1)$ and related ordered differential fields from [ADH, Chapter~16] and~\cite{AD0,ADH3}, and on a  model theoretic theorem of Ressayre and Shelah about the uniqueness of $\aleph_1$-constructible models. 

In the usual sources (see, e.g.,~\cite[Chapter~IX, \S{}4]{Baldwin} or~\cite[Chapter~IV, \S{}3.9]{Shelah}), this theorem is   obtained as a special case of an isomorphism theorem   for a general
notion of  ``constructible structure'' defined axiomatically.
The latter plays an important role in stability theory, but its usefulness outside the stable context
is perhaps not as well-known as it should be: it gives a quick proof of Esterle's original theorem; see Corollary~\ref{cor:Esterle RCF}. 
It also easily allows us to establish versions of Esterle's theorem for 
certain o-minimal expansions of real closed fields.  The proposition below is one example, where
again Kaplansky's uniqueness theorem is inapplicable~\cite{KKS}:

\begin{propUnnumbered}
Up to isomorphism over $\R$, $\No(\omega_1)$ is the only 
$\eta_1$-ordered exponential field  
elementarily
equivalent to $\R_{\exp}$ which is a union of an increasing
sequence of short elementary substructures containing~$\R$.
\end{propUnnumbered}

\noindent
That   $\No(\omega_1)$ allows a representation as in the proposition was already shown by  van den Dries and Ehrlich~\cite{vdDE}.
For more on ordered exponential subfields of $\No(\omega_1)$ see~\cite{EK}.
We don't know whether in the proposition ``elementary substructures'' can be replaced by ``ordered exponential subfields''.

In order to make the Ressayre-Shelah   Theorem  more accessible, and since we actually require a slight variant of it (to take into account the fact that  
  the differential field~$\No(\omega_1)$ is not $\aleph_1$-saturated), we  include a self-contained proof of this theorem in Appendix~\ref{app:RS}. To verify that $\No(\omega_1)$ is $\aleph_1$-constructible relies on
  the constructibility  of the  ``Newton-Liouville closure''  introduced in~[ADH].
  This is shown in \cite{ADH6}, but in the present paper we include another proof of this fact based on a 
criterion 
for the constructibility of prime models which is of independent interest. It was communicated to us by Laskowski in 2019, and is included in Appendix~\ref{app:cons}.

\subsection*{Organization of the paper}
We begin by first treating  expansions of ordered sets with less structure:
in Sections~\ref{sec:ordered sets} and~\ref{sec:moderate oags and ofields} we review Esterle's theorems 
about moderate ordered sets, moderate ordered abelian groups, and moderate ordered fields
in the light of the Ressayre-Shelah Theorem, and
we abstract from this analysis a  general   isomorphism
theorem which we apply to prove the proposition above.
In Section~\ref{sec:moderate H-flds} we then turn to  moderate pre-$H$-fields, and   prove our main theorem.  
The appendices contain   model theoretic material:
in Appendix~\ref{app:cons} we recall basic facts about constructible structures and give Laskowski's criterion, and
Appendix~\ref{app:RS} contains
 the promised  proof of our version of the Ressayre-Shelah Theorem.

\subsection*{Notations and terminology}
We generally follow the conventions from [ADH]. In Section~\ref{sec:moderate H-flds} we   assume familiarity with the basic definitions
and results about  $H$-fields
 from~[ADH].
(For  
a summary of relevant material from~[ADH] and  a list of errata, see~\cite{ADH5}.)
In particular, $m$,~$n$ range over $\N=\{0,1,2,\dots\}$.
A sequence of elements of some set is said to be {\it well-indexed}\/ if it is indexed by the elements of an infinite well-ordered set without largest element, and {\it countable}\/ if it is indexed by the elements of a countable ordered set. We say that a   sequence $(S_\rho)$ of subsets of a set~$S$ is {\it continuous}\/ if 
whenever~$\{\sigma:\sigma<\rho\}$ is nonempty with no largest element, then~$S_\rho=\bigcup_{\sigma<\rho} S_\sigma$.
All model theoretic languages and structures are assumed to be one-sorted, and~$\alpha$,~$\beta$ range over ordinals.

\subsection*{Acknowledgements} 
This research was funded in whole or in part by the Austrian
Science Fund (FWF) 10.55776/ESP450. For open access purposes, the author has applied a CC BY public
copyright licence to any author accepted manuscript version arising from this submission. 
We thank Chris Laskowski for permission to include Proposition~\ref{prop:Laskowski} and the example discussed in Lemma~\ref{lem:T_G}, and Miguel Moreno
for directing us to \cite{Hyttinen}. 

\subsection*{No AI declaration} 
No AI was used in the research for and writing of this paper.

\section{Moderate Ordered Sets}\label{sec:ordered sets}

\noindent
We begin by recalling basic properties of short ordered sets, and then
introduce our chief object of interest, the ordered set $\No(\omega_1)$.
This is an example of what we call a
{\it moderate ordered set}\/: an
increasing union of short ordered sets.
 Moderate ordered sets were first considered in \cite[13L]{GJ}, and studied by Esterle in the 1980s; cf.~\cite[Chapter~1]{DW}.
(In \cite[Definition~1.7]{DW}, short ordered sets are called $\alpha_1$-sets, and
 moderate ordered sets are called $\beta_1$-sets. The ``short'' terminology comes from~\cite[pp.~88]{Rosenstein}, whereas ``moderate'' is ours:
 a moderate $\eta_1$-ordered set is long, but only moderately so.)
We then give a proof of Esterle's isomorphism theorem for moderate $\eta_1$-ordered sets using the theorem of Ressayre-Shelah.

\subsection*{Short ordered sets}
Let $S$ be an ordered set. Let $S^*$ denote $S$ equipped with the reverse ordering. Recall that $S$ is said to be short if it satisfies one of the following equivalent conditions:
\begin{enumerate}
\item[(S1)]   all well-ordered subsets of $S$ 
and of $S^*$ are countable;
\item[(S2)]  there are no embeddings of $\omega_1$ into $S$ or $S^*$;
\item[(S3)] each ordered subset  of $S$ has cofinality~$\le\omega$ and coinitiality~$\leq\omega$.
\end{enumerate}
If  $S$ is short, then so are~$S^*$ and every ordered subset of~$S$. If~$S$ is countable, then it is short; more generally, if
 $S$ is a union of countably many short ordered subsets, then~$S$ is short.
If $S\to S'$ is a surjective increasing map between ordered sets and~$S$ is short, then so is $S'$; similarly with ``decreasing'' instead of ``increasing''. 
If the order topology of $S$ is second countable, then $S$ is short \cite[Lemma~5.12]{AD1}. In particular, the real line (the ordered set of real numbers) is short.
Each $\eta_1$-ordered set has uncountable cofinality, hence is long (i.e., not short).
For the next lemma and its corollary, due to Hausdorff and Urysohn, see \cite[Lemma~5.13, 
Corollaries~5.14, 5.15]{AD1}:

\begin{lemma}\label{lem:embed short into eta1}
If $S$ is short and $T$ is an $\eta_1$-ordered set, then any embedding of an ordered subset of $S$ into $T$ extends to an embedding~${S\to T}$. In particular, there exists an embedding $S\to T$.
\end{lemma}

\begin{cor}\label{lem:eta1 size}
Every $\eta_1$-ordered set has cardinality $\geq\frak c$. 
There is an~$\eta_1$-ordered set of cardinality $\frak c$. Every short ordered set has cardinality $\leq\frak c$.
\end{cor}

\subsection*{The ordered set $\No(\omega_1)$}
As in \cite{G}, a {\em surreal number\/} is by definition a function~$a\colon \mu \to \{{-},{+}\}$ on an ordinal $\mu=\{\alpha:\, \alpha< \mu\}$. For such $a$ we let
$l(a):=\mu$ be the {\em length}\/ of $a$. From now on we let $a$,~$b$,~$x$,~$y$ be surreal numbers. The class~$\No$ of surreal
numbers carries a canonical linear ordering $<$: $a< b$ iff $a$ is lexicographically less than $b$, where by convention we set~$a(\mu):=0$ for~${\mu\ge l(a)}$ and linearly order~$\{{-},0,{+}\}$ by ${-} < 0 < {+}$.
We also have the canonical partial ordering~$<_s$ on~$\No$ given by: $a<_s b$ (``$a$ is simpler than~$b$'') iff~$a$ is a proper initial segment of~$b$, that is, $l(a) < l(b)$, and $a|_{\mu} =b|_{\mu}$ for $\mu:=l(a)$. 
As in \cite{G}, for sets $A,B\subseteq \No$ with~$A<B$  we
let $x={A|B}$ mean that $x$ is the simplest surreal with $A<x<B$.
The ordinal $\alpha$ is identified with the surreal~$a\colon \alpha \to \{ {-},{+}\}$ with~$a(\beta)={+}$ for all~$\beta<\alpha$. 

\begin{lemma}\label{lem:l(y)}
For each  $y\in\No$ we have $y\le l(y)$. %\marginpar{is this somewhere in \cite{G}?}
\end{lemma}
\begin{proof}
By transfinite induction on $\alpha=l(y)$. This is clear if $\alpha=0$, so suppose~${\alpha>0}$.
By \cite[Theorem~2.4]{G} we have  $y={A|B}$ where $A<B$ are subsets of~$\No$
such that~$l(A\cup B)<\alpha$. Then $a\le l(a)<\alpha$ for each $a\in A$, by inductive hypothesis.
So if $\alpha<B$, then $y=\alpha$ by simplicity of $y={A|B}$;
otherwise $\alpha\ge b$ for some $b\in B$. In both cases $y\le\alpha$.
\end{proof}

\noindent
A set $S\subseteq \No$ is said to be {\em initial\/} if $x\in S$ whenever 
$x<_s y\in S$. As in \cite{ADH1} we set~$\No(\alpha)=\big\{x:\, l(x)<\alpha\big\}$, an initial subset of $\No$. 
By \cite[Lemma~4.3]{ADH1}, the ordered   subset $\No(\alpha)$ of $\No$ is short iff $\alpha<\omega_1$,
and $\No(\omega_1)=\bigcup_{\alpha<\omega_1}\No(\alpha)$.
The sequence~$\big( \No(\alpha) \big)_{\alpha<\omega_1}$ of subsets of $\No(\omega_1)$ is continuous increasing.
Moreover,  $\No(\omega_1)$ is~$\eta_1$. In fact, with $\operatorname{cf}(S)$ denoting the cofinality of an ordered set $S$ (cf.~[ADH, 2.1]), we have:

\begin{lemma}\label{lem:No(alpha) eta1}
$\No(\alpha)$ is $\eta_1$ iff $\operatorname{cf}(\alpha)\ge\omega_1$.
\end{lemma}
\begin{proof}
Suppose  $\operatorname{cf}(\alpha)\ge\omega_1$. Note that this implies that $\alpha$ is an
uncountable limit ordinal. Let $A<B$ be countable subsets of
$\No(\alpha)$. The set $l(A\cup B)$ is a countable subset of $\alpha$, and since $\operatorname{cf}(\alpha)\ge\omega_1$,
we have $\gamma:=\sup l(A\cup B)<\alpha$.
Then \cite[Theorem~2.3]{G} yields a surreal $y$ with $A<y<B$ and $l(y)\le\gamma$,
and so $y\in\No(\alpha)$.

Now suppose $\operatorname{cf}(\alpha)\le\omega$, so we have a strictly increasing sequence
$(\alpha_n)$ of ordinals with $\alpha=\sup A$ for $A:=\{\alpha_0,\alpha_1,\dots\}$.
We have $l(\alpha_n)=\alpha_n<\alpha$, so $A\subseteq\No(\alpha)$.
If $y\in\No(\alpha)$ satisfies $A<y$, then by the previous lemma we have $y\le l(y)<\alpha$,
hence $y\le \alpha_n$ for some $n$,  a contradiction. Thus $\No(\alpha)$ is not $\eta_1$.
\end{proof}

\noindent
%Thus  each $\No(\omega_n)$  is $\eta_1$, but $\No(\omega_\omega)$ isn't.
 By Lemma~\ref{lem:l(y)}, the ordinals~$<\alpha$ form a  cofinal subset of $\No(\alpha)$,  so~$\operatorname{cf}\!\big(\No(\alpha)\big)\le\abs{\alpha}$. For $\alpha=\omega_1$ we have:
 
\begin{lemma}\label{lem:cof 1}
$\operatorname{cf}\!\big(\No(\omega_1) \big)=\aleph_1$.
\end{lemma}
\begin{proof}
No sequence $(x_n)$ in~$\No(\omega_1)$ is cofinal in~$\No(\omega_1)$:  each $\beta_n:=l(x_n)$ is countable, hence so is the ordinal $\beta:=\sup_n \beta_n$,  thus~$\beta\in\No(\omega_1)$, and  $x_n\le \beta$ for each $n$ by  Lemma~\ref{lem:l(y)}.  
\end{proof}

 \begin{lemma}\label{lem:cof 2}
For $y\in\No(\omega_1)$ we have  
$\operatorname{cf}\!\big( \No(\omega_1)^{<y} \big) = \aleph_0$,
and for $\alpha>\omega_1$ we have
 $\operatorname{cf}\!\big( \No(\alpha)^{<\omega_1} \big) = \aleph_1$.
 \end{lemma}
 \begin{proof}
 For $y\in\No(\alpha)$,
  the initial segments~$y|_{\beta}$ ($\beta < l(y)$) of $y$ such that $y|_{\beta}<y$ form a cofinal subset of~$\No(\alpha)^{<y}$ (cf.~\cite[proof of Theorem~2.8]{G}),
  so~$\operatorname{cf}\!\big( \No(\alpha)^{<y} \big) \le l(y)$.
This immediately yields the first statement.
To show the second statement, let~$\alpha>\omega_1$. Then 
the initial segments of $\omega_1$ which are~$<\omega_1$ are exactly the ordinals~$\beta<\omega_1$,
so
$\operatorname{cf}\!\big( \No(\alpha)^{<\omega_1} \big) \le \aleph_1$.
Let $S\subseteq \No(\alpha)^{<\omega_1}$ be cofinal and countable.
For each $s\in S$ choose an ordinal $\beta_s$ with $s\le \beta_s <\omega_1$. Then
  $\beta:=\sup\{\beta_s:s\in S\}$ is an ordinal with $S\le\beta$, and $\beta<\omega_1$ since $\omega_1$ is regular. This contradicts the  cofinality of $S$
in $\No(\alpha)^{<\omega_1}$.
Hence $\operatorname{cf}\!\big( \No(\alpha)^{<\omega_1} \big) > \aleph_0$.
   \end{proof}

 \begin{cor}\label{cor:cof}
 If $\No(\alpha)\cong\No(\omega_1)$, then $\alpha=\omega_1$.
 \end{cor}
\begin{proof}
If $\alpha<\omega_1$, then $\operatorname{cf}\!\big(\No(\alpha)\big)\le \aleph_0<\aleph_1=\operatorname{cf}\!\big(\No(\omega_1) \big)$ 
by Lemma~\ref{lem:cof 1} and the remark before it. If $\alpha>\omega_1$, then  $\No(\alpha)\not\cong\No(\omega_1)$
follows from Lemma~\ref{lem:cof 2}.
\end{proof}
 
% \begin{lemma} $\operatorname{cf}(\No(\alpha))\le\abs{\alpha}$,   and $\operatorname{cf}(\No(\omega_1))=\aleph_1$.
% \end{lemma}
% \begin{proof}
% By Lemma~\ref{lem:l(y)}, the ordinals~$<\alpha$ form a  cofinal subset of $\No(\alpha)$,  therefore~$\operatorname{cf}(\No(\alpha))\le\abs{\alpha}$.  On the other hand, no sequence $(x_n)$ in~$\No(\omega_1)$ is cofinal in~$\No(\omega_1)$:  each $l(x_n)$ is countable, hence so is the ordinal $\beta:=\sup_n l(x_n)$,  thus~$\beta\in\No(\omega_1)$, and  $x_n\le \beta$ for each $n$ by  Lemma~\ref{lem:l(y)}.
% \end{proof}
 
\subsection*{Moderate ordered sets}
Let $S$ be an ordered set.
 Call $S$  {\it moderate}\/ if 
 there is an increasing   sequence $(S_\rho)$ of short ordered subsets of $S$ 
 such that~$S=\bigcup_\rho S_\rho$. 
 Note that  we may always arrange here    $(S_\rho)$ to be  well-indexed (after passing to a subsequence indexed by the elements
 of a cofinal well-ordered subset of $\rho$'s).
 If $S$ is moderate, then so are~$S^*$ and each ordered subset of
 $S$. If~$S\to S'$ is a surjective increasing map between ordered sets and $S$ is moderate,
 then so is~$S'$; similarly with ``decreasing'' in place of ``increasing''.
 Each short ordered set is moderate, and~$\No(\omega_1)$ is moderate but not short.
 By Lemma~\ref{lem:embed short into eta1} and transfinite induction, we   obtain:
 
 \begin{lemma}\label{lem:embed moderate into eta1}
 If $S$ is moderate and $T$ is an $\eta_1$-ordered set, then there is an embedding $S\to T$.
 \end{lemma}

 \begin{cor}\label{cor:embed moderate into eta1}
Suppose $S$ is moderate. Then $\abs{S}\le\mathfrak c$, and there is a continuous increasing se\-quence~$(S_\alpha)_{\alpha<\omega_1}$ of short ordered subsets of $S$
with $S=\bigcup_\alpha S_\alpha$.
\end{cor}
\begin{proof}
By
Lemma~\ref{lem:embed moderate into eta1},   $S$ can be identified
with an ordered subset of the $\eta_1$-ordered set $\No(\omega_1)$ of cardinality $\mathfrak c$, and   $S=\bigcup_\alpha S_\alpha$
where $S_\alpha:=S\cap\No(\alpha)$ for $\alpha<\omega_1$.
\end{proof}

\noindent
Clearly each ordered set of cardinality $\aleph_1$ is moderate. So
by the first part of the previous corollary, assuming $\operatorname{CH}$ we have:
$S$ is moderate iff $\abs{S}\le\aleph_1$.
Corollary~\ref{cor:embed moderate into eta1} also yields:

\begin{cor}\label{cor:embed moderate into eta1, 1}
If $S=\bigcup_{\alpha<\omega_1} S_\alpha$ where each $S_\alpha$ is a moderate ordered subset of~$S$,
then $S$ is moderate. If $S$ is moderate, then there are no embeddings of $\omega_2$ into~$S$ or~$S^*$.
\end{cor}

\noindent
Corollary~\ref{cor:embed moderate into eta1} is also shown in \cite[Corollary~1.14]{DW}, using a certain moderate $\eta_1$-ordered set $\text{{\bf Q}}$
constructed by Sierpi\'nski in place of $\No(\omega_1)$.
In fact $\text{{\bf Q}}\cong\No(\omega_1)$ by the following theorem of Esterle~\cite[Theorem~1.15]{DW}.
We sketch a proof using a  back-and-forth construction as in loc.~cit.:
 
\begin{theorem}\label{thm:Esterle}
Any two moderate $\eta_1$-ordered sets are isomorphic.
\end{theorem} 
\begin{proof}
Let $S$, $T$ be moderate $\eta_1$-ordered sets.
Let $\alpha$, $\beta$, $\gamma$ range over countable ordinals.
  Corollary~\ref{cor:embed moderate into eta1} yields an
increasing sequence $(S_\alpha)$ of short ordered subsets of~$S$
and an increasing sequence $(T_\alpha)$ of short ordered subsets of $T$
with $S=\bigcup_\alpha S_\alpha$ and $T=\bigcup_\alpha T_\alpha$.
By transfinite recursion we construct 
a sequence $(U_\alpha, V_\alpha, \phi_\alpha, \psi_\alpha)$
where
\begin{enumerate}
\item[(1)$_\alpha$] $U_\alpha$ is a short ordered subset of $S$ with $S_\alpha\subseteq U_\alpha$ and
$V_\alpha$ is a short ordered subset of $T$ with $T_\alpha\subseteq V_\alpha$;
\item[(2)$_\alpha$] $\phi_\alpha\colon U_\alpha\to V_\alpha$ and $\psi_\alpha \colon V_\alpha\to S$
are embeddings with $\psi_\alpha\circ\phi_\alpha=\id_{U_\alpha}$; and
\item[(3)$_\alpha$] if $\beta<\alpha$, then 
$$U_\beta\subseteq U_\alpha,\  V_\beta\subseteq V_\alpha,\ 
\phi_\alpha|_{U_\beta}=\phi_\beta,\ \psi_\alpha|_{V_\beta}=\psi_\beta,\ 
\psi_\beta(V_\beta)\subseteq U_\alpha,\  \phi_\alpha\circ\psi_\beta=\id_{V_\beta}.$$
\end{enumerate}
We take $U_0:=S_0$ and let $\phi_0\colon U_0\to T$ be an embedding
obtained from Lemma~\ref{lem:embed short into eta1}.
Put $V_0:=\phi_0(U_0)\cup T_0$, and extend $\phi_0^{-1}\colon \phi(U_0)\to S$ to an embedding 
$\psi_0\colon V_0\to S$ via Lemma~\ref{lem:embed short into eta1}.
 Then $(U_0,V_0,\phi_0,\psi_0)$ satisfy (1)$_0$, (2)$_0$, and (3)$_0$ holds vacuously.
 
 Now suppose for some $\gamma$ a sequence $(U_\alpha, V_\alpha, \phi_\alpha, \psi_\alpha)_{\alpha<\gamma}$ 
 has been constructed such that (1)$_\alpha$--(3)$_\alpha$ hold for all $\alpha<\gamma$. Put
 $$U'_\gamma:=\bigcup_{\alpha<\gamma} \psi_\alpha(V_\alpha),\qquad U_\gamma:=U'_\gamma\cup S_\gamma.$$
 Then $U_\gamma$ is short and $S_\gamma\subseteq U_\gamma$. Let $\phi'_\gamma\colon U'_\gamma\to T$ be the common extension of the embeddings $\psi_\alpha^{-1}\colon \psi_\alpha(V_\alpha)\to T$ ($\alpha<\gamma$).
 %It is easy to verify that for $\alpha<\gamma$ we have $U_\alpha\subseteq U'_\gamma$ and $\phi'_\gamma|U_\alpha=\phi_\alpha$.
 Lemma~\ref{lem:embed short into eta1} yields an extension~${\phi_\gamma\colon U_\gamma\to T}$
 of $\phi'_\gamma$. Then
 $V_\gamma:=\phi_\gamma(U_\gamma)\cup T_\gamma$
 is a short ordered subset of~$T$ with~$T_\gamma\subseteq V_\gamma$. By Lemma~\ref{lem:embed short into eta1} again
 we obtain an extension of $\phi_\gamma^{-1}\colon \phi_\gamma(U_\gamma)\to S$ to an embedding~$\psi_\gamma\colon T_\gamma\to S$. One now verifies that 
 (1)$_\alpha$--(3)$_\alpha$ hold  for all~$\alpha<\gamma+1$. 
 
 This finishes the inductive construction. Now  the common extension of all $\phi_\alpha$ to an embedding $S\to T$ 
 is an isomorphism $S\xrightarrow{\ \cong }T$ as required.
 \end{proof}

\noindent
We now give another proof of   Theorem~\ref{thm:Esterle} which is efficient but may seem to be overkill, since it uses the Ressayre-Shelah theorem~\ref{thm:RS} about
the uniqueness of $\aleph_1$-constructible models. (For the notions ``$\aleph_1$-isolated'' and ``$\aleph_1$-constructible''  see Appendix~\ref{app:RS}.) However, it provides a hint for the proof of the main
theorem stated in the introduction, which we put to the test by first establishing   analogues for ordered groups and ordered fields in Section~\ref{sec:moderate oags and ofields}, before moving on to $H$-fields in Section~\ref{sec:moderate H-flds}. 
In the following we construe ordered sets as $\mathcal L$-structures in the natural way, where~$\mathcal L=\mathcal L_{\operatorname{O}}=\{ {\le} \}$ is
the language of ordered sets. Note that each $\eta_1$-ordered set is a model of the   $\mathcal L$-theory
$\operatorname{DLO}$ of dense ordered sets without endpoints [ADH, B.6.1(4)].
Let now $S$ be a dense ordered set without endpoints.
It is well-known that  $\operatorname{DLO}$   is complete and  has quantifier elimination, so
if   $A\subseteq S$ and~${b\in S\setminus A}$, then~$\tp(b|A)$  is determined by the cut in $A$ realized by $b$,
thus if in addition $A$ is short, then~$\tp(b|A)$ is $\aleph_1$-isolated. This immediately yields:

\begin{lemma}\label{lem:short constr}
If  $B$ is a short ordered subset of $S$,
then $B$
is $\aleph_1$-constructible over each subset of $B$ \textup{(}in $S$\textup{)}.
\end{lemma}
 
\noindent
As a consequence, we obtain:

\begin{cor}\label{cor:short constr}
Suppose $S$ is moderate. Then $S$ is $\aleph_1$-con\-structible.
\end{cor}
\begin{proof}
Corollary~\ref{cor:embed moderate into eta1} yields an increasing  sequence
$(S_\alpha)_{\alpha<\omega_1}$ of   short ordered subsets of~$S$ with $S=\bigcup_{\alpha} S_\alpha$. 
By the previous lemma,  
$S_{\alpha}$ is $\aleph_1$-constructible over $\bigcup_{\beta<\alpha} S_\beta$. Hence~$S$ is $\aleph_1$-constructible    by Lemma~\ref{lem:cont}.
\end{proof}

\noindent
QE for  $\operatorname{DLO}$ also implies that  the $\aleph_1$-saturated
models of  $\operatorname{DLO}$ are exactly the $\eta_1$-ordered sets. Hence  Theorem~\ref{thm:Esterle} follows
immediately from the case $\kappa=\aleph_1$ of the Ressayre-Shelah Theorem~\ref{thm:RS}. \qed

\medskip
\noindent
\noindent
As a special case, Theorem~\ref{thm:Esterle} yields Hausdorff's well-known result that any two $\eta_1$-ordered sets of size $\aleph_1$ are isomorphic. 
By Lemma~\ref{lem:No(alpha) eta1}, if $\alpha<\omega_1$, then $\No(\alpha)$ is not $\eta_1$, and  by Corollary~\ref{cor:embed moderate into eta1, 1}, if $\alpha\ge\omega_2$, then $\No(\alpha)$ is not moderate.
Combining Corollary~\ref{cor:cof} and  Theorem~\ref{thm:Esterle}, we also obtain:

\begin{cor}
$\No(\alpha)$ is moderate and $\eta_1$ iff $\alpha=\omega_1$.
\end{cor}

%\begin{remarks}
%By Lemma~\ref{lem:No(alpha) eta1}, if $\alpha<\omega_1$, then $\No(\alpha)$ is not $\eta_1$, and  by Corollary~\ref{cor:embed moderate into eta1, 1}, if $\alpha\ge\omega_2$, then $\No(\alpha)$ is not moderate. Are there $\alpha$ with $\omega_1<\alpha<\omega_2$ such that $\No(\alpha)$ is both  $\eta_1$ and moderate? The answer might depend on set theory:  If~$\alpha>\omega_1$, then every function $\omega_1\to \{{-},{+}\}$  belongs to $\No(\alpha)$, so $\abs{\No(\alpha)}\ge 2^{\aleph_1}$, hence if also $2^{\aleph_0} < 2^{\aleph_1}$, then $\abs{\No(\alpha)}>  2^{\aleph_0}=\abs{\No(\omega_1)}$, thus $\No(\alpha)$ cannot be $\eta_1$ and moderate, by Theorem~\ref{thm:Esterle}.
% \end{remarks}

\noindent
The final results in this section complement   Corollary~\ref{cor:embed moderate into eta1}:

\begin{lemma}\label{lem:long} Suppose $S$  is long, and $(S_\rho)$ is an increasing sequence of short ordered subsets of $S$ with $S=\bigcup_\rho S_\rho$.
Then some strictly increasing   sequence~$(\rho_\alpha)_{\alpha<\omega_1}$ is cofinal in the index set of $(S_\rho)$.
%with $S=\bigcup_{\alpha<\omega_1} S_{\rho_\alpha}$.
\end{lemma}
\begin{proof} Take a strictly increasing or strictly decreasing sequence $(s_\alpha)_{\alpha<\omega_1}$ in $S$.
Let~$\beta<\omega_1$ and suppose
we have constructed a strictly increasing sequence 
 $(\rho_{\alpha})_{\alpha< \omega_1}$ of indices
such that $s_\alpha\in S_{\rho_{\alpha}}$ for all $\alpha<\beta$.
Then $\bigcup_{\alpha<\beta} S_{\rho_\alpha}$ is short (as a countable union of short ordered subsets of $S$),
whereas $S$ is not, so there is some $\rho$ with~$\rho>\rho_\alpha$ for all $\alpha<\beta$, and we  
can take $\rho_\beta\ge\rho$ such that $s_\beta\in S_{\rho_\beta}$.
Transfinite recursion  thus yields a strictly increasing sequence $(\rho_{\alpha})_{\alpha< \omega_1}$ of indices
such that $s_\alpha\in S_{\rho_{\alpha}}$ for all $\alpha<\omega_1$. Then $(\rho_{\alpha})_{\alpha< \omega_1}$ is cofinal
in our index set, since $\rho>\rho_{\alpha}$ for all $\alpha<\omega_1$ implies that $s_\alpha\in S_\rho$ for each $\alpha<\omega_1$, so $S_\rho$ is long: a contradiction.
\end{proof} 

\begin{cor}
Suppose $S$ is  $\eta_1$. Then the index set of every
  increasing sequence~$(S_\rho)$ of   short ordered subsets 
of $S$ with $S=\bigcup_\rho S_\rho$ has   cofinality~$\omega_1$.
\end{cor}
\begin{proof}
By Theorem~\ref{thm:Esterle} it suffices to treat the case $S=\No(\omega_1)$, so $\omega_1$ is an ordered subset of $S$. 
By the previous lemma, the index set of every
  increasing sequence~$(S_\rho)$ of   short ordered subsets 
of $S$ with $S=\bigcup_\rho S_\rho$ has    cofinality~$\le\omega_1$.
Towards a contradiction we     assume that we have a countable ordinal~$\beta$ and an increasing sequence $(S_\alpha)_{\alpha<\beta}$ of short ordered subsets of $S$ with~$S=\bigcup_{\alpha<\beta} S_\alpha$.  Let~$\alpha$ range over~$\beta$. Then the ordered subset  $C_\alpha:=\omega_1\cap S_\alpha$ of the short ordered set~$S_\alpha$ has countable cofinality. Hence $C_\alpha$ is bounded in~$\omega_1$, since~${\operatorname{cf}(\omega_1)=\omega_1}$.  With~$\gamma_\alpha:=\sup C_\alpha$ we thus have $\gamma_\alpha<\omega_1$, and from $\omega_1=\bigcup_{\alpha}C_\alpha$ we now obtain~$\omega_1=\sup \omega_1=\sup_{\alpha} \gamma_\alpha<\omega_1$, a contradiction.
\end{proof}

\noindent
The following consequence of the preceding result is used in the next section:

\begin{cor}\label{cor:A ctble}
Suppose $S$ is $\eta_1$ and $(S_\rho)$ is an increasing sequence of   short ordered subsets 
of $S$ with $S=\bigcup_\rho S_\rho$, and let $A\subseteq S$ be countable. Then there is a $\rho$ with $A\subseteq S_\rho$. 
\end{cor}
\begin{proof}
For $a\in A$ take $\rho_a$ with~$a\in S_{\rho_a}$.
Since $A$ is countable and the index set of~$(S_\rho)$ has uncountable cofinality by the previous corollary, there is a $\rho$ 
with~$\rho_a<\rho$ for each $a\in A$, and then~$A\subseteq\bigcup_{a\in A}S_{\rho_a}\subseteq S_\rho$ as required.
\end{proof}

\section{Moderate Ordered Groups and Moderate Ordered Fields}\label{sec:moderate oags and ofields}

\noindent
We first recall basic facts about short ordered abelian groups and short ordered fields, before
defining the moderate versions of these structures. We prove Esterle's isomorphism theorems
for $\eta_1$-ordered moderate ordered abelian groups and $\eta_1$-ordered moderate real closed ordered fields, again
using the Ressayre-Shelah Theorem. We then give an o-minimal generalization of these theorems, leading to
a proof of the proposition from the introduction.

\subsection*{Short ordered abelian groups and short ordered fields}
Let $\Gamma$ be an ordered abelian group. 
 Recall from [ADH, 2.4]  that  the archimedean class of $\gamma\in\Gamma$ is
$$[\gamma]\ :=\ \big\{ \delta\in\Gamma:\  \text{$\abs{\gamma}\le n\abs{\delta}$ and  $\abs{\delta}\le n\abs{\gamma}$ for some $n\ge 1$} \big\}.$$
We write $[\gamma]_\Gamma$ instead of $[\gamma]$ if we want to stress the dependence on $\Gamma$. We equip~$[\Gamma]=\big\{[\gamma]:\gamma\in\Gamma\big\}$ with the ordering satisfying
$[\gamma] \le [\delta]$ iff $\abs{\gamma}\leq n\abs{\delta}$ for some $n \ge 1$.
 If~$\Delta$ is an ordered subgroup of $\Gamma$, then for each $\delta\in\Delta$ we have $[\delta]_\Delta=[\delta]_\Gamma\cap\Delta$, 
 and we have an embedding $[\delta]_\Delta\mapsto[\delta]_\Gamma\colon [\Delta] \to [\Gamma]$ of ordered sets 
via which we identify~$[\Delta]$ with an ordered subset of $[\Gamma]$.

For (ordered)  Hahn products $H[S,\R]$, see [ADH, 2.2, 2.4]. The following useful characterization of short ordered abelian groups
is essentially due to Esterle~\cite[Lemme~2.2]{Esterle}.

\begin{lemma}\label{lem:short char}
For an ordered abelian group $\Gamma$, the following are equivalent:
\begin{enumerate}
\item[\textup{(i)}] $\Gamma$ is short;
\item[\textup{(ii)}] the ordered set $[\Gamma]$ is short;
\item[\textup{(iii)}] $\Gamma$ embeds into $H[S,\R]$ for some short $S$.
\end{enumerate}
\end{lemma}

\noindent
In particular, every archimedean ordered abelian group   is short.

\begin{cor}\label{cor:short oag}
Let $\Delta\subseteq\Gamma$ be an extension of ordered abelian groups. Then
$$\text{$\Gamma$ is short} \quad\Longleftrightarrow\quad \text{$\Delta$ and $[\Gamma]\setminus[\Delta]$ are short.}$$
In particular,  if $\operatorname{rank}_{\Q}(\Gamma/\Delta)\le \aleph_0$, then  $\Gamma$ is short iff $\Delta$ is short,
and if $\Delta$ is convex, then $\Gamma$ is short iff $\Delta$ and $\Gamma/\Delta$ are short.
\end{cor}

\noindent
Thus the divisible hull of a short ordered abelian group remains short.
Let $\Omega$ be an ordered abelian group and $\Delta$, $\Delta'$ be ordered subgroups of $\Omega$
such that~$\Omega=\Delta+\Delta'$. If $\Delta$ is short and 
$\operatorname{rank}_{\Q}(\Delta')\le \aleph_0$, then $\Omega$ is short, by Corollary~\ref{cor:short oag};
but in general it may happen that both $\Delta$ and $\Delta'$ are short, but $\Omega$ is not: for an example see the next subsection.
We also have a version of Lemma~\ref{lem:short char} for ordered valued fields (see~\cite[Lemma~1.3]{AD0}):

\begin{lemma}\label{lem:short ofield}
Let $K$ be an ordered field equipped with a convex valuation.  
Then $K$ is short iff its ordered residue field and value group are short.
\end{lemma}

\noindent
Hence if an ordered field $K$ is short, then so is its real closure.
(Equip $K$ with the standard valuation, whose valuation ring is the convex hull of $\Q$ in $K$; its residue field is archimedean.)
If $K$  as in Lemma~\ref{lem:short ofield} is short and $L$ is an ordered field extension of $K$ with a convex valuation 
that makes it an immediate  extension of~$K$, then $L$ is short. Moreover, by \cite[Lemma~1.4]{AD0}:

\begin{lemma}\label{kl} Let $K$ be a short ordered field and $L$ an ordered field extension of countable transcendence degree over $K$. Then $L$ is short. 
\end{lemma}

\noindent
The following two algebraic variants of Lemma~\ref{lem:embed short into eta1} are due to Esterle; cf.~\cite[2.37]{DW}.
For   proofs see \cite[Lemmas~5.21, 5.22]{AD1}.

\begin{lemma}\label{shortetaab}
Let $\Delta$ be a short ordered abelian group and $\Gamma$ a divisible $\eta_1$-ordered abelian group.  
Then any  embedding of an ordered subgroup of $\Delta$ into $\Gamma$ extends to an embedding~${\Delta\to \Gamma}$. 
%In particular, there exists an embedding $\Delta\to\Gamma$.
\end{lemma}

\begin{lemma}\label{lem:embed short ordered fields} Any embedding of an ordered subfield of a short ordered field $K$ into
a real closed $\eta_1$-ordered field $L$ extends to an embedding $K\to L$.
%Let $K$ be a short ordered field and $L$ a real closed $\eta_1$-ordered field.
%Then any embedding of an ordered subfield of $K$ into $L$ extends to an embedding $K\to L$.
%In particular, there exists an embedding $K\to L$.
\end{lemma}

\noindent
Thus by the previous two lemmas, each divisible $\eta_1$-ordered abelian group contains an isomorphic copy of the ordered additive group   $\R$. Moreover,   the ordered field
$\R$ admits an embedding into each real closed $\eta_1$-ordered field $K$.
In fact, the ordered field $\T$ of transseries is also short (cf.~\cite[Corollary~5.20]{AD1}), thus also embeds into such $K$.

\subsection*{A cautionary example}
We give an example of an ordered field extension $\Omega$ of~$\R$ and two short  
ordered subfields $K$, $L$ of $\Omega$ containing $\R$   such that the 
subfield~$K(L)$ of  $\Omega$ generated by $K\cup L$ (in fact, even the additive subgroup~${K+L}$ of $K(L)$) is not short.
For this, with $\alpha$ ranging over the countable ordinals, let $\Gamma$ be any divisible ordered abelian group which contains a strictly increasing sequence~$(\gamma_\alpha)$  and an element $\varepsilon$ satisfying
$0<n\varepsilon<\gamma_\alpha$ for all~$\alpha$ and~${n\ge 1}$.
Consider the real closed ordered field extension $\Omega:=\R(\!(t^\Gamma)\!)$ of~$\R$. 
Then~$z_\alpha:=t^{\gamma_\alpha} \prec t^{\Q\varepsilon}$,  and the sequence $(z_\alpha)$ is   
strictly increasing.
The ordered subfield $K:=\R(\!(t^{\Q\varepsilon})\!)$ of $\Omega$ is short (Lemma~\ref{lem:short ofield}).
We have $\operatorname{trdeg}(K|\R) = \mathfrak c\ge\aleph_1$, so we may
choose a family $(w_\alpha)$ of elements of $K$ which are algebraically
independent over $\R$,  put~$v_\alpha:=w_\alpha+z_\alpha$,
and let $L$ be the subfield of $\Omega$ generated by the~$v_\alpha$ over $\R$.
By Taylor expansion, for any $P\in\R[X_1,\dots,X_m]$ and countable ordinals~$\alpha_1<\cdots<\alpha_m$
we have $$P(v_{\alpha_1},\dots,v_{\alpha_m})=P(w_{\alpha_1},\dots,w_{\alpha_m})+\delta\quad\text{
where 
$\delta\prec t^{\Q\varepsilon}$,}$$ and since $P(w_{\alpha_1},\dots,w_{\alpha_m})\in K^\times$,
this yields  $P(v_{\alpha_1},\dots,v_{\alpha_m})\sim P(w_{\alpha_1},\dots,w_{\alpha_m})$.
Hence $(v_\alpha)$ is also algebraically independent over $\R$, and
the field embedding $L\to K$ over $\R$ with $v_\alpha\mapsto w_\alpha$ for each $\alpha$ is order-preserving; in particular, $L$ is short.
However, $z_\alpha=w_\alpha-v_\alpha\in K+L$, showing that $K+L$ is not short.

\subsection*{Moderate ordered abelian groups}
Let $\Gamma$ be an ordered abelian group. 
We say that $\Gamma$ is {\it moderate}\/ if there is an increasing sequence $(\Gamma_\rho)$ of
short ordered subgroups of $\Gamma$ with $\Gamma=\bigcup_\rho \Gamma_\rho$.
In this case the underlying ordered set of $\Gamma$ is moderate, but it does not seem to be known
whether conversely each ordered abelian group with moderate underlying ordered set is
also moderate as an ordered abelian group. (See the first open question in~\cite[Chapter~12]{DW}.) 
This does hold if one assumes $\operatorname{CH}$, since then an ordered abelian group $\Gamma$ is moderate iff
$\abs{\Gamma}\le\aleph_1$.

If $\Gamma$ is moderate, then so is each ordered subgroup of $\Gamma$
and the divisible hull of $\Gamma$, as well as
the group~$\Gamma$ equipped with the reverse ordering. If~$\Gamma\to\Delta$ is a surjective morphism of ordered abelian groups and $\Gamma$ is moderate, then so is $\Delta$.
Note that if~$\Gamma$ is moderate, then $\Gamma=\bigcup_\rho \Gamma_\rho$ for some well-indexed increasing
sequence  $(\Gamma_\rho)$ of
short ordered subgroups of $\Gamma$, where we may assume each~$\Gamma_\rho$
to be divisible provided $\Gamma$ is divisible.

\begin{exampleNumbered}\label{ex:No(omega1) add}
We refer to \cite[Chapters~3, 4]{G} for the definition of the ring operations on $\No$ making $\No$ a real closed ordered field extension of~$\R$.
By \cite[Corollary~3.1]{vdDE}, $\No(\alpha)$ is an additive subgroup of $\No$ iff 
$\alpha$ is {\it additively indecomposable,}\/ that is,
$\alpha=\omega^\beta$ for some $\beta$. The countable additively indecomposable ordinals are cofinal in $\omega_1$.
This exhibits $\No(\omega_1)$ as a continuous increasing union of the short subgroups~$\No(\omega^\beta)$ where $\beta<\omega_1$,
thus $\No(\omega_1)$ is moderate.
The ordinals of the form~$\omega^{\omega^\beta}$ for some $\beta$ are called {\it multiplicatively indecomposable.}\/ We also remark that 
by \cite[Corollary~4.4]{vdDE},
$\No(\alpha)$ is a subring of $\No$ iff $\alpha$ is multiplicatively indecomposable,
and $\No(\alpha)\supseteq\R$ iff $\alpha\ge\omega$.
In particular, $\No(\omega_1)$ is also a continuous increasing union of the short ordered $\R$-linear subspaces
$\No(\omega^{\omega^\beta})$ where $\beta<\omega_1$.
\end{exampleNumbered}

\noindent
From Lemma~\ref{shortetaab} and transfinite induction we obtain:

\begin{lemma}\label{lem:embed moderate into eta1, DOAG}
Every moderate ordered abelian group embeds into each  divisible $\eta_1$-ordered abelian group.
\end{lemma}

\noindent
In the same way as Lemma~\ref{lem:embed moderate into eta1} implied Corollary~\ref{cor:embed moderate into eta1},  from Example~\ref{ex:No(omega1) add} and the previous lemma we obtain:

\begin{cor}\label{cor:embed moderate into eta1, DOAG}
For each  moderate ordered abelian group $\Gamma$ there is a continuous increasing se\-quence~$(\Gamma_\alpha)_{\alpha<\omega_1}$ of short ordered subgroups of $\Gamma$
with $\Gamma=\bigcup_\alpha \Gamma_\alpha$. If in addition $\Gamma$ is divisible, then we may choose
each $\Gamma_\alpha$ also to be divisible.
\end{cor}

\noindent
By Lemma~\ref{lem:embed moderate into eta1, DOAG}, any two moderate divisible $\eta_1$-ordered  abelian groups 
are mutually embeddable. In fact, by the analogue of Theorem~\ref{thm:Esterle} for ordered abelian groups, also due to Esterle (cf.~\cite[Theorem~1.48]{DW}):

\begin{theorem}\label{thm:Esterle DOAG}
Any two  divisible moderate $\eta_1$-ordered abelian groups are isomorphic. % to~$\No(\omega_1)$.
\end{theorem}

\noindent
Trying to prove Theorem~\ref{thm:Esterle DOAG} in a similar way by a back-and-forth construction as the first proof of
Theorem~\ref{thm:Esterle}  runs into the problem illustrated by the ``cautionary example'' above:
the sum of two short ordered subgroups of an ordered abelian group may fail to be short.
Thus if $\Gamma$, $\Delta$ are  divisible moderate $\eta_1$-ordered abelian groups,
with short ordered subgroups 
 $\Gamma_0$, $\Delta_0$, respectively, and
 $\phi_0\colon\Gamma_0\to\Delta$ is an embedding, then it is not clear how to extend its
 inverse $\phi_0^{-1}\colon \phi_0(\Gamma_0)\to\Gamma$ to an embedding of $\phi_0(\Gamma_0)+\Delta_0$ into $\Gamma$.
 The proof of Theorem~\ref{thm:Esterle DOAG} given in loc.~cit.~therefore pursues a different strategy: given
 a divisible moderate $\eta_1$-ordered abelian group~$\Gamma$, one first shows that the ordered set $S:=[\Gamma]$ is  moderate
 $\eta_1$, and then constructs an isomorphism  from $\Gamma$ onto the ordered subgroup of $H[S,\R]$ 
 consisting of those~$a\in H[S,\R]$ such that $\supp a$ is countable.
  This relies on a relative version of the Hahn Embedding Theorem for divisible ordered abelian groups~\cite[Theorem~1.35]{DW}.
We go around this obstacle by using instead the Ressayre-Shelah theorem as in the second proof of Theorem~\ref{thm:Esterle}:

\begin{proof}[Proof of Theorem~\ref{thm:Esterle DOAG}]
Let $\mathcal L=\{{\le},0,{-},{+}\}$ be the language of ordered abelian groups, and view ordered abelian groups as
$\mathcal L$-structures in the natural way. The 
theory $\operatorname{DOAG}$ of nontrivial divisible ordered abelian groups admits QE and is complete [ADH, B.11.12].
Let $\Gamma\models \operatorname{DOAG}$ and $A$ be a divisible ordered subgroup of $\Gamma$.
By QE, the type of each $\gamma\in\Gamma\setminus A$ over~$A$ is determined by the cut in $A$ realized by~$\gamma$,
and the definable closure of $A\cup\{\gamma\}$ in~$\Gamma$ equals $A+\Q\gamma$ [ADH, B.11.13].
This implies   that if $\Gamma$ is short, then it is $\aleph_1$-constructible over $A$.
Now suppose $\Gamma$ is moderate. Then  Corollary~\ref{cor:embed moderate into eta1, DOAG} yields
an increasing sequence $(\Gamma_\alpha)_{\alpha<\omega_1}$ of divisible short ordered subgroups of $\Gamma$
with $\Gamma=\bigcup_\alpha\Gamma_\alpha$, and by the observation above, $\Gamma_\alpha$ is $\aleph_1$-constructible
over $\bigcup_{\beta<\alpha}\Gamma_\beta$; so $\Gamma$ is $\aleph_1$-constructible by Lemma~\ref{lem:cont}.
Moreover, again by QE, the $\aleph_1$-saturated models of~$\operatorname{DOAG}$ are exactly those whose
underlying ordered set is~$\eta_1$. Hence the theorem follows from Theorem~\ref{thm:RS}.
\end{proof}

\subsection*{Moderate ordered fields}
Let $K$ be an ordered field. We call $K$ {\it moderate}\/ if there is an increasing  sequence $(K_\rho)$ of
short ordered subfields of $K$ (which may be taken to be well-indexed) such that~$K=\bigcup_\rho K_\rho$.
If $K$ is moderate, then so is each ordered subfield of $K$, as well as the real closure of $K$.
If $K=\bigcup_\rho K_\rho$ is moderate and real closed, then  replacing  each $K_\rho$ by its real closure inside $K$,
we can arrange each $K_\rho$ to be real closed.

\begin{exampleNumbered}\label{ex:No(omega1) fld}
Ordinals $\beta$ such that $\omega^\beta = \beta$ are called {\it $\varepsilon$-numbers.}\/
The smallest countable $\varepsilon$-number is $\varepsilon_0:=\sup\{\omega,\omega^\omega,\omega^{\omega^\omega},\dots\}$.
By \cite[Corollary~4.9]{vdDE}, $\No(\alpha)$ is a subfield of $\No$ iff $\alpha$ is an $\varepsilon$-number.
Moreover, the countable $\varepsilon$-numbers are cofinal in $\omega_1$; cf.~\cite[Lemma~2.1]{ADH1}.
Hence $\No(\omega_1)$ is a moderate ordered subfield of~$\No$.
We also note that by \cite[Proposition~4.7(2)]{vdDE}, if $\alpha$ is an $\varepsilon$-number, then the field $\No(\alpha)$
is real closed.
\end{exampleNumbered}

\noindent
The next lemma (generalizing \cite[Corollary~2.28]{DW}) provides more examples:

\begin{lemma}\label{lem:trdeg aleph1}
Let $K\supseteq E$ be an ordered field extension with
$\operatorname{trdeg}(K|E)\le\aleph_1$
such that $E$ is short. Then $K$ is moderate.
\end{lemma}
\begin{proof}
With $\alpha$, $\beta$ ranging over countable ordinals, let
$(y_\alpha)$ be an enumeration (repetitions allowed) of a transcendence basis of $K$ over $E$ and
for each $\beta$ let~$K_\beta:=E(\{y_\alpha:\alpha<\beta\})$.
Then $\operatorname{trdeg}(K_\beta|E)\le\aleph_0$, so 
$K_\beta$ is short by Lemma~\ref{kl}.
\end{proof}

\noindent
Thus every ordered field extension $K$ of $\R$ with  $\operatorname{trdeg}(K|\R)\le\aleph_1$ is moderate.
A {\it Haus\-dorff field}\/ is by definition a subfield of the ring $\mathcal C$ of germs of  continuous functions $(a,+\infty)\to\R$ ($a\in\R$). Each Hausdorff field turns into an ordered field in a natural way; see, e.g., \cite[Section~1]{ADH2}. Since $\abs{\mathcal C}=\mathfrak c$, Lemma~\ref{lem:trdeg aleph1} also yields:

\begin{cor}\label{cor:hausdorff}
If \textup{CH} holds, then each  Hausdorff field is moderate.
\end{cor}

\noindent
From Lemma~\ref{lem:embed short ordered fields} we obtain by transfinite induction:

\begin{lemma}\label{lem:embed moderate into eta1, RCF}
Let $K$ be a moderate  ordered field and $L$ be an  $\eta_1$-ordered real closed field.
Then $K$ embeds into $L$. Moreover, if in addition $K$, $L$ are ordered field extensions of $\R$,
then there is an embedding $K\to L$ over $\R$.
\end{lemma}

\noindent
Together with Example~\ref{ex:No(omega1) fld} this yields:

\begin{cor}\label{cor:embed moderate into eta1, RCF}
Let $K$ be a moderate  ordered field.
Then there is an increasing se\-quence~$(K_\alpha)_{\alpha<\omega_1}$ of short  ordered subfields of $K$
with $K=\bigcup_\alpha K_\alpha$. If in addition~$K$ is real closed, then we can choose here each $K_\alpha$ to be real closed, and
if~$K$ is an ordered field extension of $\R$, then we can
choose   each $K_\alpha$ to contain~$\R$.
\end{cor}

\noindent
We   have an analogue of Theorem~\ref{thm:Esterle DOAG} for $\eta_1$-ordered real closed fields:

\begin{theorem}\label{thm:Esterle RCF}
Any two moderate real closed $\eta_1$-ordered fields are isomorphic.
\end{theorem}
\begin{proof}
Let $\mathcal L=\{ {\le},0,1,{-},{+},{\,\cdot\,}\}$ be the language of ordered rings
and $\operatorname{RCF}$ the $\mathcal L$-theory of real closed ordered fields.
Then $\operatorname{RCF}$ has QE and is complete [ADH, B.12.13, B.12.14]. Let $K$ be a real closed
ordered field and $A$ be a real closed ordered subfield of $K$. Then the type of each $b\in K\setminus A$ over $A$ is
determined by the cut in $A$ realized by $b$ [ADH, B.12.15], and
the definable closure of $A\cup\{b\}$ equals the real closure of the ordered subfield of $K$ generated by $A\cup\{b\}$ in $K$ [ADH, B.12.17]. As in the proof of Theorem~\ref{thm:Esterle DOAG},
this implies that if $K$ is short, then it is $\aleph_1$-constructible over $A$, and
hence, using Corollary~\ref{cor:embed moderate into eta1, RCF} instead of Corollary~\ref{cor:embed moderate into eta1, DOAG},
that if $K$ is moderate, then it is $\aleph_1$-constructible.
Moreover, by QE, a real closed ordered field is $\aleph_1$-saturated iff its underlying ordered set is $\eta_1$.
Thus the theorem follows from Theorem~\ref{thm:RS}.
\end{proof}

\noindent
As a consequence of Theorem~\ref{thm:Esterle DOAG}, we obtain Alling's result~\cite{Alling} that
any two divisible $\eta_1$-ordered abelian groups of size $\aleph_1$ are isomorphic.
Likewise, the previous theorem implies that any two real closed $\eta_1$-ordered fields of
size $\aleph_1$ are isomorphic~\cite{EGH}.
These are  instances of a more general theorem about the uniqueness up to isomorphism of
elementarily equivalent saturated structures of the same size; cf.~\cite[Theorem~4.3.5]{Marker}.

\medskip
\noindent
We can strengthen Theorem~\ref{thm:Esterle RCF} to obtain another result of Esterle~\cite[Theorem~2.23]{DW}:
the isomorphism in question can be taken over~$\R$. (Recall here that each real closed $\eta_1$-ordered 
field contains a copy of the ordered field~$\R$.)

\begin{cor}\label{cor:Esterle RCF}
Any two moderate real closed $\eta_1$-ordered field extensions of $\R$ are isomorphic over $\R$.
\end{cor}
\begin{proof}
Let $\mathcal L$ be the language of ordered rings as  in the proof of Theorem~\ref{thm:Esterle RCF} and
 $\mathcal L_{\R}$ be its expansion by names for the elements of $\R$. View each ordered field extension of $\R$ as an $\mathcal L_{\R}$-structure in the natural way, and
let $\operatorname{RCF}_{\R}$ be the  theory of the $\mathcal L_{\R}$-structure~$\R$.
Then $\operatorname{RCF}_{\R}$ also has QE. Let $K$ be a real closed ordered field extension of $\R$, so~$K\models\operatorname{RCF}_{\R}$; cf.~[ADH, B.11.6].
As in the proof of Theorem~\ref{thm:Esterle RCF} we see that  if $K$ is short, then it is  
$\aleph_1$-constructible over each of its   real closed ordered subfields containing~$\R$.
Moreover, if $K$ is moderate, then by Corollary~\ref{cor:embed moderate into eta1, RCF}, $K$
is the union of a  well-indexed increasing sequence of  real closed short ordered subfields of~$K$ containing $\R$,
hence   $K$ is $\aleph_1$-constructible.
In order to be able to apply Theorem~\ref{thm:RS}, it suffices to check that 
if the underlying ordered set of $K$ is~$\eta_1$, then  $K$
is $\aleph_1$-saturated. So suppose $K$ is~$\eta_1$ and let~$p\in\St_1(A)$ where $A\subseteq K$ is countable.
Take some $y$ in an elementary extension~$K^*$ of $K$ which realizes $p$.
Let $F$ be the real closure  in $K$ of the ordered subfield $\R(A)$ of $K$. Then the ordered subfield $F(y)$
of $K^*$ is short by Lemma~\ref{kl}. Hence by Lemma~\ref{lem:embed short ordered fields} we have an
embedding $\iota\colon F(y)\to K$ over $F$,  and then $\iota(y)$ realizes~$p$ in~$K$.
\end{proof}

\noindent
Again (just like the proof of  Theorem~\ref{thm:Esterle DOAG}), the proof of the previous corollary given in loc.~cit.~proceeds differently, and
relies on a version of Kaplansky's embedding theorem~\cite[Theorem~2.17]{DW}: 
\begin{quote}
{\it Let $K$ be a real closed ordered field extension of~$\R$, with standard valuation $v\colon K^\times\to\Gamma$,
  let $K_0$ be an ordered   subfield containing~$\R$, and~$\Gamma_0:=v(K_0^\times)$;
then each ordered   field embedding~${K_0\to \R(\!(t^{\Gamma_0})\!)}$ over~$\R$ extends to an ordered  field em\-bed\-ding~${K\to\R(\!(t^{\Gamma})\!)}$.}\/\end{quote} Inter alia, the proof   in loc.~cit.~also shows that
each moderate real closed $\eta_1$-ordered field extension $K$ of~$\R$ 
is of the form $K=\bigcup_\rho K_\rho$ where $(K_\rho)_{\rho<\omega_1}$ is an increasing sequence
of short spherically complete real closed ordered subfields of $K$, each containing $\R$.
Here and below, ``spherically complete'' refers to the standard valuation.

Let now $\varepsilon$ range over the countable $\varepsilon$-numbers. In the ``natural'' rep\-re\-sen\-ta\-tion~$\No(\omega_1)=\bigcup_{\varepsilon}\No(\varepsilon)$
of $\No(\omega_1)$ as a union of an increasing sequence of short real closed ordered subfields containing $\R$,
none of the $\No(\varepsilon)$
is spherically complete~\cite[remark~(3) after Proposition~4.7]{vdDE}.
However, for each additive subgroup~$\Gamma$ of~$\No(\omega_1)$ 
we have a spherically complete ordered subfield $\R[[\omega^\Gamma]]$ of $\No(\omega_1)$ (see, e.g., \cite[Section~1]{ADH1}). Here $\R[[\omega^{\No(\varepsilon)}]]$ is an immediate extension
 of $\No(\varepsilon)$,
 and~$\R[[\omega^{\No(\varepsilon)}]]$ is short by~\cite[Proposition~4.1]{ADH1}. So $\No(\omega_1)=\bigcup_\varepsilon \R[[\omega^{\No(\varepsilon)}]]$ is an alternative representation of~$\No(\omega_1)$ as a union of
 an increasing sequence of short real closed ordered subfields of~$\No(\omega_1)$ containing $\R$,
 each spherically complete.
 
An $\R$-algebra $A$ is {\it normable}\/ if there exists  an $\R$-algebra norm
on $A$. (See \cite[Chapter~5]{DW}.)
%that is, a map $\dabs{\,\cdot\,}\colon A\to\R^{\ge}$ such that for all $a,b\in A$, $r\in\R$:
%\begin{enumerate}
%\item $\dabs{a}=0$ iff $a=0$;
%\item $\dabs{a+b}\le\dabs{a}+\dabs{b}$;
%\item $\dabs{ra}=\abs{r}\dabs{a}$;
%\item $\dabs{ab}\le\dabs{a}\dabs{b}$.
%\end{enumerate}
Let $\mathcal O$ be  the convex hull of $\R$ in $\No(\omega_1)$. 
By Theorem~\ref{cor:Esterle RCF} and a deep result of Esterle~\cite[Th\'eor\`eme~4.1]{Esterle78} (see also \cite[Theorem~5.7.18]{Dales}), the $\R$-algebra $\mathcal O$ is normable. 
It would be interesting to know whether the representation~$\No(\omega_1)=\bigcup_\varepsilon \R[[\omega^{\No(\varepsilon)}]]$  can be used
to give a more direct proof of this fact.
We may also ask: is the convex hull of $\R$ in any Hausdorff field extension of $\R$   normable?
(By Corollary~\ref{cor:hausdorff} and Lemma~\ref{lem:embed moderate into eta1, RCF}, this holds assuming $\operatorname{CH}$.)
 
\subsection*{An o-minimal generalization} 
We now distill the common features of the proofs of Theorems~\ref{thm:Esterle DOAG} and~\ref{thm:Esterle RCF}
and show a model theoretic generalization, and apply this to characterize the ordered exponential field $\No(\omega_1)$.
Throughout we fix a language~$\mathcal L$ extending the language~$\mathcal L_{\operatorname{O}}=\{ {\le} \}$
of ordered sets. 
Call an $\mathcal L$-structure {\it short}\/ if its  $\mathcal L_{\operatorname{O}}$-reduct is a short ordered set;
likewise with ``$\eta_1$'' in place of ``short''.
We also let $T$ be a complete $\mathcal L$-theory containing the $\mathcal L_{\operatorname{O}}$-theory of ordered sets,
and we let $\mathbf M=(M;{\le},\dots)$  range over models of $T$.

\begin{definition}\label{def:moderate}
We call $\mathbf M$   {\it moderate}\/ if
there is an increasing sequence~$(\mathbf M_\rho)$ of short substructures of $\mathbf M$ such that $M=\bigcup_\rho M_\rho$,
and  {\it strongly moderate}\/ if we can additionally choose each $\mathbf M_\rho$ to be an elementary substructure of $\mathbf M$.
%there is an increasing sequence $(\mathbf M_\rho)$ of short elementary substructures of $\mathbf M$ such that~$M=\bigcup_\rho M_\rho$.
\end{definition}

\noindent
In both cases we may take $(\mathbf M_\rho)$ to additionally be well-indexed. Moreover:

\begin{lemma}\label{lem:continuous}
Suppose $\mathbf M$ is moderate. Then there is a continuous increasing sequence 
$(\mathbf M_\alpha)_{\alpha<\omega_1}$ of short substructures of $\mathbf M$ with $M=\bigcup_{\alpha<\omega_1} M_\alpha$.
If $T$ is inductive and $\mathbf M$ is strongly moderate, then we may additionally arrange $\mathbf M_\alpha\preceq\mathbf M$ for each $\alpha<\omega_1$.
\end{lemma}
\begin{proof}
This is clear if $M$ itself is short (take $\mathbf M_\alpha:=\mathbf M$ for each $\alpha<\omega_1$). Suppose otherwise. Then
Lemma~\ref{lem:long} yields an increasing sequence 
$(\mathbf M_\alpha)_{\alpha<\omega_1}$ of short substructures of $\mathbf M$ with $M=\bigcup_{\alpha<\omega_1} M_\alpha$.
If $\alpha<\omega_1$ is a limit,  replace $\mathbf M_\alpha$ by 
the substructure $\bigcup_{\beta<\alpha} \mathbf M_\beta$ of $\mathbf M_\alpha$, which remains short since $\alpha$ is countable.
\end{proof}

\noindent
If $\mathcal L$ is countable and $T$ is o-minimal, then clearly each $\eta_1$-ordered model of $T$ is  $\aleph_1$-saturated (and hence $\aleph_1$-rich: cf.~Appendix~\ref{app:RS}).
Without restrictions on $\mathcal L$, we have:

\begin{lemma}\label{lem:aleph1-sat}
Suppose  for each $\mathbf M$ and short $\mathbf N\preceq\mathbf M$:
\begin{enumerate}
\item[($\ast$)]
if~$b,c\in M\setminus N$ realize the same cut in $N$, then $\tp(b|N)=\tp(c|N)$.
\end{enumerate}
Then every $\eta_1$-ordered strongly moderate model of $T$ is $\aleph_1$-saturated.
\end{lemma}
\begin{proof}
Suppose $\mathbf M$ is $\eta_1$-ordered and $(\mathbf M_\rho)$ is an
increasing sequence of short elementary substructures of $\mathbf M$ with $M=\bigcup_\rho M_\rho$.
Let  $A$ be countable and~${p\in\St_1(A)}$.
Corollary~\ref{cor:A ctble} yields a $\rho$ with $A\subseteq M_\rho$. 
We may assume that~$p$ is not realized in~$\mathbf M_\rho$: otherwise we are done. 
Take a $b$ in an  elementary extension of~$\mathbf M$
 realizing~$p$; so~$b\notin M_\rho$.
Since~$\mathbf M$ is $\eta_1$ and $M_\rho$ is short, we get a~${c\in M\setminus M_\rho}$ realizing the same cut in~$M_\rho$ as $b$.
Then~$\tp(b|M_\rho)=\tp(c|M_\rho)$ by ($*$)
and so $p=\tp(b|A)=\tp(c|A)$, hence~$c$ realizes~$p$.
\end{proof}

\noindent
If $T$ is o-minimal, then
clearly ($\ast$) holds for all models $\mathbf N\preceq\mathbf M$ of $T$.
Moreover, if~$T$ is o-minimal and $\mathbf M$ is $\aleph_1$-saturated, then every short model of
$T$ elementarily embeds into $\mathbf M$ (see \cite[Corollary~2.5]{AG}).
Hence from Lemma~\ref{lem:aleph1-sat} and transfinite induction we obtain a version of
Lemmas~\ref{lem:embed moderate into eta1, DOAG} and~\ref{lem:embed moderate into eta1, RCF}:

\begin{cor}
If $T$ is o-minimal and
  $\mathbf M$ is $\eta_1$-ordered and strongly moderate, then every strongly moderate model of $T$ elementarily
embeds into $\mathbf M$.
\end{cor}

\noindent
From Appendix~\ref{app:cons} recall that  $T$  is said to be atomistic if  
for every $\mathbf M$ and~${A\subseteq M}$, the set of isolated points of~$\operatorname{S}_1(A)$ is dense in $\operatorname{S}_1(A)$; equivalently,
for all  such~$A$,~$\mathbf M$  there is an $\mathbf N\preceq\mathbf M$ with $A\subseteq N$ that is con\-struc\-tible over~$A$. 
%Each such~$\mathbf N$ is prime over $A$, and any   model of $T$ whose underlying set also contains~$A$ and is constructible over $A$ is isomorphic to $\mathbf N$ over $A$ (by the case~$\kappa=\aleph_0$ of Theorem~\ref{thm:RS}). 
Call $\mathbf M$ {\it tight}\/ if for all short $\mathbf N\preceq \mathbf M$ and $b\in M\setminus N$, if
$c$ is an element of an elementary extension of~$\mathbf N$ realizing the same cut in $N$ as $b$, then
$\tp(b|N)=\tp(c|N)$. In this case, for such $b$, $\mathbf N$, the type $\tp(b|N)$ is  isolated by the set $$\{a<x:a\in N,\ a<b\}\cup\{x<a:a\in N,\ b<a\}$$ of $\mathcal L_N$-formulas, and hence is $\aleph_1$-isolated since $N$ is short.
Also note:
if $\mathbf M$ is tight, then so are $\mathbf M_A$ as well as every elementary substructure of $\mathbf M$, and $(\ast)$ holds for all short~$\mathbf N\preceq\mathbf M$.

\begin{lemma}\label{lem:aleph1-const}
Suppose $T$ is atomistic and    $\mathbf M$ is tight. Then:
\begin{enumerate}
\item[\textup{(i)}]
if $\mathbf M$ is short, then $\mathbf M$ is $\aleph_1$-constructible over each $A\subseteq M$;
\item[\textup{(ii)}]
if $\mathbf M$ is strongly moderate, then $\mathbf M$ is $\aleph_1$-constructible.
\end{enumerate}
\end{lemma}
\begin{proof}
Suppose $\mathbf M$ is short.
For each $A\subseteq M$ there is an $\mathbf N\preceq\mathbf M$ with $A\subseteq N$ which is constructible over $A$.
Moreover, if $A$ underlies an elementary substructure of $\mathbf M$ and $b\in M\setminus A$, then $\tp(b|A)$ is
$\aleph_1$-isolated by the remarks preceding the lemma.
These observations yield~(i). 
To show (ii) suppose $\mathbf M$ is strongly moderate.
Take an increasing well-indexed sequence $(\mathbf M_\rho)$ of short elementary substructures of $\mathbf M$
with $M=\bigcup_\rho M_\rho$. Then each $\mathbf M_\rho$ is
 $\aleph_1$-constructible over $\bigcup_{\sigma<\rho} M_\sigma$, by (i).
Hence by Lemma~\ref{lem:cont}, $\mathbf M$ is $\aleph_1$-constructible.
\end{proof}
 
\noindent
Call $T$ tight if any model of it is tight.
Lemmas~\ref{lem:aleph1-sat} and~\ref{lem:aleph1-const} combined with  Theorem~\ref{thm:RS} for  $\kappa=\aleph_1$ now imply:

\begin{prop}\label{prop:ast}
If $T$ is atomistic and  tight,
then any two strongly moderate 
 $\eta_1$-ordered models of $T$ are isomorphic.
\end{prop}

\noindent
If $T$ is o-minimal, then $T$ is atomistic  by~\cite[Lemma~3.1]{PS}, and clearly  $T$ is tight. Hence from the previous proposition we obtain:

\begin{cor}\label{cor:o-min}
If $T$ is o-minimal, then any two $\eta_1$-ordered strongly moderate models of $T$ are isomorphic.
\end{cor}

\noindent
Theorems~\ref{thm:Esterle DOAG} and~\ref{thm:Esterle RCF} follow from Corollary~\ref{cor:o-min}.
We explain this in the case of Theorem~\ref{thm:Esterle RCF}, the case of Theorem~\ref{thm:Esterle DOAG} being similar.
Let $\mathcal L:=\{ {\le}, 0, 1, {-}, {+}, {\,\cdot\,}\}$ be the language of ordered   rings and
and $\mathcal L^\iota:=\mathcal L\cup\{\iota\}$ where  $\iota$ is a new unary function symbol. View fields as
$\mathcal L^\iota$-structures in the natural way, with $\iota$ interpreted by the function~$a\mapsto a^{-1}$, where $0^{-1}:=0$. The $\mathcal L^\iota$-theory  of real closed ordered fields is complete and o-minimal, and  each of its moderate models is strongly moderate, by the remarks preceding Example~\ref{ex:No(omega1) fld}, thus Corollary~\ref{cor:o-min} applies. 
We remark that the ordered fraction field of a short ordered integral 
domain may fail to be short~\cite{Ci1,Ci2}; this motivates the inclusion of the function symbol $\iota$.

\begin{question}
Is every moderate o-minimal structure   strongly moderate?
\end{question}

\noindent
Now let $\mathcal L_{\exp}:=\mathcal L\cup\{\exp\}$ be the language of ordered exponential rings,
and construe ordered exponential fields as $\mathcal L_{\exp}$-structures in the natural way.
Equip   the ordered field $\No$ with Gonshor's exponential function~${\exp\colon\No\to\No^>}$. (See~\cite[Chapter~10]{G}.)
By~\cite[Corollary~2.2]{vdDE}, the $\mathcal L_{\exp}$-structure $\No$ is an elementary extension of the ordered exponential field
$\R_{\exp}$ of real numbers. Moreover, by \cite[Corollary~5.5]{vdDE}, for each $\varepsilon$-number $\varepsilon$,
$\No(\varepsilon)$ underlies an elementary substructure of~$\No$.
Hence  
 $\No(\omega_1)$ is an $\eta_1$-ordered strongly moderate model of $\Th(\R_{\exp})$.
Since~$\R_{\exp}$ is o-minimal~\cite{Wilkie}, the previous corollary   yields:

\begin{cor}\label{cor:Rexp}
Up to isomorphism,   $\No(\omega_1)$ is the only 
$\eta_1$-ordered strongly moderate ordered exponential field which is elementarily equivalent to $\R_{\exp}$.
\end{cor}

\noindent
This is almost verbatim the proposition stated in the introduction safe for ``up to isomorphism over $\R$''.
To obtain this variant, expand  $\mathcal L_{\exp}$ to the
language $\mathcal L_{\exp,\R}$ by adding
names for the elements of $\R$, and apply Corollary~\ref{cor:o-min}  to the theory of the
natural $\mathcal L_{\exp,\R}$-expansion of $\R_{\exp}$.

Finally, let  $\R_{\operatorname{an},\exp}$ be the expansion of $\R_{\exp}$ by restricted analytic functions: 
see~\cite{vdDM}, which establishes the o-minimality of~$\R_{\operatorname{an},\exp}$.
Theorem~2.1 in \cite{vdDE}   shows that~$\No$ 
expands to an elementary extension of  $\R_{\operatorname{an},\exp}$, and then for each $\varepsilon$-number~$\varepsilon$,
$\No(\varepsilon)$ underlies an elementary substructure of  $\No$, by
Corollary~5.5 in loc.~cit.
Thus from Corollary~\ref{cor:o-min} we also obtain:

\begin{cor}
Up to isomorphism over $\R$, $\No(\omega_1)$ is the only 
$\eta_1$-ordered strongly moderate model of $\Th(\R_{\operatorname{an},\exp})$.
\end{cor}

\section{Moderate  $H$-Fields}\label{sec:moderate H-flds}

\noindent
In this section we introduce moderate (pre-) $H$-fields and prove the main theorem of the paper.
This requires  the constructibility of the Newton-Liouville closure of a pre-$\HLO$-field,
which we deduce from some facts about this closure in~[ADH] using the constructibility criterion
from Appendix~\ref{app:cons}.
We also need to improve the isomorphism criterion from Proposition~\ref{prop:ast}:
  this is Theorem~\ref{thm:ast}, the proof of which uses the generalized version~\ref{thm:RS} of the Ressayre-Shelah Theorem.

\subsection*{Short pre-$H$-fields}
We begin by   recalling a basic result about short pre-$H$-fields from \cite[Theorem~3.4]{AD0}:

\begin{theorem}\label{thm:preH short}
Let $K$ be a short pre-$H$-field and $L$ a  pre-$H$-field extension of $K$ and $\d$-algebraic over $K$ with short ordered residue field. Then $L$ is short.
\end{theorem}

\noindent
We mention some useful special cases.
First, by [ADH, p.~445], each pre-$H$-field~$K$ has a ``smallest'' $H$-field extension,  the {\em $H$-field hull $\operatorname{H}(K)$}\/ of $K$. Since $\operatorname{H}(K)$ is $\d$-algebraic over $K$, with the same residue field
as $K$ (see [ADH, p.~444]),  by Lemma~\ref{lem:short ofield} and Theorem~\ref{thm:preH short}  we get (cf.~\cite[Lemma~3.1]{AD0}): 

\begin{lemma}\label{hfh} If $K$ is a short pre-$H$-field, then $\operatorname{H}(K)$ is short.
\end{lemma}

\noindent
Next let $K$ be an $H$-field, $L$ an extension field of $K$, and $D$ a subfield of $L$ containing the constant field~$C=C_K$
of $K$ 
such that $K$ and $D$ are linearly disjoint over $C$ and $L=K(D)$.
Equip~$L$ with the unique derivation that extends that on $K$ and is trivial on $D$.
Suppose also that $D$ comes equipped
with an ordering making $D$ an ordered field extension of~$C$.
Then   $L$ has unique field ordering extending the orderings of $K$ and $D$ in which the valuation ring
of $L$ is convex, and with this ordering, $L$ is an $H$-field, by~[ADH, 10.5.16]; moreover, by Theorem~\ref{thm:preH short}:

\begin{lemma}
Suppose $D$ and $K$ are short. Then $L$ is short.
\end{lemma}

\noindent
An $H$-field is called {\it closed}\/ if it is Liouville closed, $\upo$-free, and newtonian.
 By~[ADH], the closed $H$-fields with small derivation are
precisely the models of the elementary theory of $\T$ as an ordered valued differential
field.
The following version of Lemma~\ref{lem:embed short ordered fields} for pre-$H$-fields is \cite[Proposition~3.4]{AD0}:

\begin{prop}\label{prop:7.6}
 Let  $K$ be a short pre-$H$-field and $L$ be an $\eta_1$-ordered closed $H$-field.
 Then any embedding of an  $\upo$-free pre-$H$-subfield of $K$ with the same residue field as $K$ into $L$
 extends to an embedding $K\to L$.
\end{prop}

\noindent
We also recall Lemma~3.6 and Corollary~3.7 from~\cite{AD0}. 
A valued differential field $K$ is said to have {\em very small derivation\/} if $f\preceq 1\Rightarrow f'\prec 1$
for all $f\in K$.

\begin{lemma}\label{lem:extend elem map} Let $L$ be an $\eta_1$-ordered closed $H$-field with small derivation 
and constant field $\R$. Then 
any short pre-$H$-field with very small derivation and ar\-chi\-me\-dean residue field embeds into $L$.
\end{lemma}

\noindent
Let $\mathcal C^{<\infty}$ be the subring of $\mathcal C$ consisting of those germs which
for each $n$, have a $C^n$-representative   $(a,+\infty)\to\R$, where $a\in\R$ may depend on~$n$.
Equip $\mathcal C^{<\infty}$  with the  derivation such that 
each $C^1$-function $f\colon(a,+\infty)\to\R$  ($a\in\R$) whose germ lies in $\mathcal C^{<\infty}$
we have $(\text{germ of $f$})'=\text{germ of $f'$}$.
A {\it Hardy field}\/ is a differential subfield of the differential ring $\mathcal C^{<\infty}$.
(See \cite{Ros} for basic facts about Hardy fields.)
Each Hardy field is a Hausdorff field, and hence in particular an ordered  field
(cf.~the remarks before Corollary~\ref{cor:hausdorff}). 
A Hardy field~$H$ is {\it smooth}\/ if each $f\in H$ has a $C^\infty$-representative,
and {\it analytic}\/ if each $f\in H$ has a real analytic representative.
Each maximal Hardy field contains $\R$ and is a closed $H$-field  by~\cite{ADH4},
and is $\eta_1$-ordered by~\cite{ADH2};
likewise with ``maximal'' replaced by ``maximal smooth'' or ``maximal analytic'' (cf.~\cite{AD1}).
Hence from Lemma~\ref{lem:extend elem map} we immediately obtain:

\begin{cor}\label{cor:7.8}
Any short pre-$H$-field with very small derivation and archimedean residue field embeds into every maximal Hardy field. Likewise with ``maximal'' replaced by  ``maximal smooth'', respectively
``maximal analytic''. 
\end{cor}

\subsection*{Moderate pre-$H$-fields}
Let $K$ be an ordered differential field. Call $K$  {\it moderate}\/ if 
 there is an increasing   sequence $(K_\rho)$ of short  ordered differential subfields of $K$ 
 such that $K=\bigcup_\rho K_\rho$. As usual, we may assume here $(K_\rho)$ to be well-indexed. If $K$ is short, then it is moderate, and if $K$ is moderate then so is each   ordered differential subfield of $K$.
 In the next lemma we equip $\No(\omega_1)$ with the Berarducci-Mantova derivation $\der_{\operatorname{BM}}$  (see the introduction), which by \cite{ADH1} turns $\No(\omega_1)$ into a closed $H$-field with small derivation and constant field $\R$ (hence $\No(\omega_1)\equiv\T$ as ordered valued differential fields).
 The proof of \cite[Corollary~3.8]{AD0}  then shows:
 
\begin{lemma}\label{lem:No(omega1) moderate}
 The  ordered differential field $\No(\omega_1)$ is  moderate. 
\end{lemma}
 
\noindent 
The following analogue of Lemma~\ref{lem:trdeg aleph1} yields more examples:

{\sloppy
\begin{lemma} \label{lem:trdeg aleph1, H}
Suppose $E$ is a short ordered differential subfield of $K$ such that~${\operatorname{trdeg}(K|E)\le\aleph_1}$. Then $K$ is moderate.
\end{lemma}}
\begin{proof}
With $\alpha$, $\beta$ ranging over countable ordinals, let
$(y_\alpha)$ be an enumeration (repetitions allowed) of a transcendence basis of $K$ over $E$ and
for each $\beta$ let $K_\beta$ be the pre-$H$-subfield 
$E\<\{y_\alpha:\alpha<\beta\}\>$ of $K$.
Then $\operatorname{trdeg}(K_\beta|E)\le\aleph_0$, so 
$K_\beta$ is short by Lemma~1.4.
\end{proof}
 
\begin{cor}
If \textup{CH} holds, then each  Hardy field is moderate.
\end{cor}

\noindent
Suppose $K$ is a pre-$H$-field.  Let $(K_\rho)$ be an increasing  sequence of short   pre-$H$-subfields of $K$ 
 such that $K=\bigcup_\rho K_\rho$ (so $K$ is moderate as ordered differential field).  Then
 $\operatorname{H}(K)=\bigcup_\rho \operatorname{H}(K_\rho)$ where the $H$-field hull
 $\operatorname{H}(K_\rho)$ of $K_\rho$ inside $\operatorname{H}(K)$ is short by   Lemma~\ref{hfh},
 so $\operatorname{H}(K)$ is moderate.
Next a moderate analogue of Theorem~\ref{thm:preH short}:

\begin{prop}\label{prop:moderate dalg}
Suppose $K$ is a moderate pre-$H$-field and let $E$ be a pre-$H$-field extension of~$K$ and $\d$-algebraic over $K$ with short residue field.
Then $E$ is moderate.
\end{prop}
\begin{proof}
Let $(K_\rho)$ be an increasing   sequence of short pre-$H$-subfields of~$K$ with $K=\bigcup_\rho K_\rho$. 
Let $K_\rho^{\operatorname{da}}$ be the $\d$-closure of $K_\rho$ in $E$; then $E=\bigcup_\rho K_\rho^{\operatorname{da}}$, and by Theorem~3.4, each $K_\rho^{\operatorname{da}}$ is short.
\end{proof}

\noindent
Let $\mathcal L:=\{ {\le}, {\preceq}, 0, 1, {-}, {+}, {\,\cdot\,}, \der\}$ be as in [ADH, Chapter~16],
and let $\iota$ be a new unary function symbol and
$\mathcal L^\iota:=\mathcal L\cup\{\iota\}$.
View pre-$H$-fields as $\mathcal L^\iota$-structures in the natural way.
Then a pre-$H$-field is moderate qua ordered differential field  iff  it is moderate qua
$\mathcal L^\iota$-structure (as defined in~\ref{def:moderate}).
By the next lemma and model completeness of the $\mathcal L^\iota$-theory of closed $H$-fields [ADH, 16.2.5], every moderate closed $H$-field with short constant field is even strongly moderate in this sense:

\begin{lemma}\label{lem:moderate closed}
Suppose $K$ is a moderate closed $H$-field with short constant field. Then there is a  well-indexed continuous increasing  sequence $(K_\rho)$ of short closed $H$-subfields of~$K$  
with the same constant field as $K$ such that $K=\bigcup_\rho K_\rho$.
\end{lemma}
\begin{proof}
Lemma~\ref{lem:continuous} yields a  well-indexed continuous increasing   sequence $(K_\rho)$ of short pre-$H$-subfields of~$K$ with $K=\bigcup_\rho K_\rho$.
  Let  $K_\rho^{\operatorname{da}}$ be the $\d$-closure of $K_\rho$ in~$K$.
Then $K_\rho^{\operatorname{da}}$ is a closed $H$-subfield of~$K$ with the same constant field, by 
\cite[Corollary~5.5]{ADH3},
  $K_\rho^{\operatorname{da}}$ is short by Theorem~\ref{thm:preH short}, and $K=\bigcup_\rho K_\rho^{\operatorname{da}}$.
  \end{proof}

\noindent
Let $\mathbf K=(K,I,\Lambda,\Omega)$ be a pre-$\HLO$-field. From [ADH, Chapter~16] recall that $\mathbf K$ has a {\it Newton-Liouville closure}\/:
a closed $\HLO$-field extension which embeds over $K$ into any closed $\HLO$-field
 extending~$\mathbf K$.  Any two Newton-Liouville closures of $\mathbf K$ are isomorphic over $K$.
 In fact, no Newton-Liouville closure of $\mathbf K$ has a proper closed pre-$\HLO$-subfield which contains $\mathbf K$.
We can thus speak of {\it the}\/ Newton-Liouville closure of $\mathbf K$, and denote it by $\mathbf K^{\operatorname{nl}}$. (See  [ADH,  16.4.8, 16.4.9].) 
The next lemma and its corollary generalize Lemma~\ref{lem:extend elem map} and Corollary~\ref{cor:7.8}.

 \begin{lemma}\label{lem:3.6 moderate}
 Let 
 $K$ be a moderate pre-$H$-field with very small derivation and archimedean ordered residue field~$\res(K)$,
and  $L$ be an $\eta_1$-ordered closed $H$-field with small derivation and~${C_L=\R}$.
  Then~$K$ embeds into $L$.
 \end{lemma}
  \begin{proof}
  Expand $K$ to a  pre-$\HLO$-field $\mathbf K$.  The proof of  [ADH,  16.4.9] shows that~$K^{\operatorname{nl}}$ is $\d$-algebraic over $K$ and~$\res(K^{\operatorname{nl}})$ is the real closure of $\res(K)$, and hence ar\-chi\-me\-dean. By Proposition~\ref{prop:moderate dalg}, $K^{\operatorname{nl}}$ is moderate; thus, replacing~$K$ by~$K^{\operatorname{nl}}$ we arrange~$K$ to be a closed $H$-field with small derivation. From Lemma~\ref{lem:moderate closed} we obtain a 
   well-indexed continuous increasing sequence~$(K_\rho)$ of short closed $H$-subfields of~$K$  
with the same constant field as $K$ such that $K=\bigcup_\rho K_\rho$. Lemma~\ref{lem:extend elem map} yields an embedding~$h_0\colon K_0\to L$, and then
Proposition~\ref{prop:7.6} and an easy induction on $\rho$ yields for each $\rho$ an embedding~$h_\rho\colon K_\rho\to L$ such that $h_\rho|_{K_\sigma}=h_\sigma$
for $\sigma\le\rho$. Then the common extension of the $h_\rho$ is an embedding $K\to L$.
  \end{proof}

\noindent
Lemma~\ref{lem:No(omega1) moderate} and the next corollary   provide plenty of  moderate $\eta_1$-ordered  Hardy fields extending $\R$ which
are a closed $H$-fields:
 
\begin{cor}\label{cor:embed moderate into Hardy}
Any moderate pre-$H$-field with very small derivation and archi\-me\-dean residue field embeds into every maximal Hardy field. Likewise with ``maximal'' replaced by  ``maximal smooth'', respectively
``maximal analytic''. 
\end{cor}
\begin{proof}
By the remarks before Corollary~\ref{cor:7.8} and Lemma~\ref{lem:3.6 moderate}.
\end{proof}

\noindent
Combining Lemma~\ref{lem:trdeg aleph1, H} and Corollary~\ref{cor:embed moderate into Hardy} yields a strengthening of
Corollary~7.4 in \cite{AD1}: every Hardy field of transcendence degree~$\le\aleph_1$ over its constant field is  
isomorphic to an analytic Hardy field.

\begin{cor}
Let $K$ be a moderate pre-$H$-field  with very small derivation and archimedean residue field. Then
$K$ embeds into $\No(\omega_1)$, so
there is an increasing sequence $(K_\alpha)_{\alpha<\omega_1}$ of short pre-$H$-subfields of $K$ with $K=\bigcup_{\alpha<\omega_1} K_\alpha$.
\end{cor}
\begin{proof}
Applying Lemma~\ref{lem:3.6 moderate} with $L=\No(\omega_1)$ yields an embedding $K\to\No(\omega_1)$ via which we identify
$K$ with a pre-$H$-subfield of $\No(\omega_1)$. With $\alpha$ ranging over the countable infinite limit ordinals let $E_\alpha$
be as in the proof of Corollary~3.8 of \cite{AD0}, and~$K_\alpha:=E_\alpha\cap K$. Then $(K_\alpha)$   is an increasing sequence of
short pre-$H$-subfields of $K$ with $K=\bigcup_{\alpha} K_\alpha$.
\end{proof}

\subsection*{Constructibility of the Newton-Liouville closure redux}
Let $\mathcal L=\mathcal L^{\iota}_{\HLO}$ be the (countable) language of $\HLO$-fields from [ADH, Chapter~16] and view
pre-$\HLO$-fields as $\mathcal L$-structures  in the natural way. 
Then for each pre-$\HLO$-field $\mathbf K$, the Newton-Liouville closure $\mathbf K^{\operatorname{nl}}$ of $\mathbf K$  is prime over~$K$ and minimal over $K$. (See the remarks before Lemma~\ref{lem:3.6 moderate}.)
Together with model completeness of the theory $T_{\HLO}^{\operatorname{nl},\iota}$ of closed $\HLO$-fields [ADH, 16.2],
Corollary~\ref{cor:M A-constructible} thus yields:

\begin{theorem}\label{thm:nl closure constructible}
The Newton-Liouville closure $\mathbf K^{\operatorname{nl}}$ of  $\mathbf K$ is constructible over $K$.
\end{theorem}

\noindent
For a   proof of this fact with a more algebraic flavor see \cite{ADH6}. As a consequence of Theorem~\ref{thm:nl closure constructible}, each of the two completions of $T_{\HLO}^{\operatorname{nl},\iota}$ (see [ADH, 16.6.3]) is atomistic.
 
\subsection*{An isomorphism criterion}
Let $\mathcal L$ be a language  extending the language $\mathcal L_{\operatorname{O}}$
of ordered sets, and let $T$ be a complete $\mathcal L$-theory containing the $\mathcal L_{\operatorname{O}}$-theory of ordered sets. 
If $T$ is tight, then any strongly moderate $\eta_1$-ordered model of $T$ is $\aleph_1$-saturated, by Lemma~\ref{lem:aleph1-sat}.
However, the differential field $\No(\omega_1)$ is not $\aleph_1$-saturated.
Thus for use in the $H$-field context we require a   generalization of Proposition~\ref{prop:ast}.
The proof employs Theorem~\ref{thm:RS general} and the relation $\equiv_{\aleph_1}$ from Appendix~\ref{app:RS}.
%We   recall from Appendix~\ref{app:eh} that $\mathbf M$ is said to be hereditary if for each $A\subseteq M$ there is a smallest (with respect to the substructure relation) elementary substructure  $\operatorname{eh}_{\mathbf M}(A)=\operatorname{eh}_{\mathbf M}(A)$ of $\mathbf M$ whose underlying set contains~$A$. In this case, $\operatorname{eh}(A)$  is constructible over $A$ (see the remarks preceding Corollary~\ref{cor:eh cont}).

\begin{theorem}\label{thm:ast}
Suppose $T$ is atomistic and $\mathbf M,\mathbf N\models T$   are  strongly moderate, $\eta_1$-ordered, and tight.
Then $\mathbf M\cong\mathbf N$.
\end{theorem}
\begin{proof}
By Lemma~\ref{lem:aleph1-const}, $\mathbf M$, $\mathbf N$ are $\aleph_1$-constructible.
Thanks to Theorem~\ref{thm:RS general} it remains to show
$\mathbf M\equiv_{\aleph_1}\mathbf N$. For this let $A$ be a countable common parameter set of $\mathbf M$ and $\mathbf N$
with $\mathbf M_A\equiv\mathbf N_A$, and~$b\in M$. We need to show that $p:=\tp(b|A)$ is realized in $\mathbf N$.
As in the proof of Lemma~\ref{lem:aleph1-sat} we obtain a short  $\mathbf M_0\preceq\mathbf M$ with~$A\subseteq M_0$.
Since $T$ is atomistic we may assume~$\mathbf M_0$ to be prime over $A$,   so we obtain an elementary embedding
$\mathbf M_0\to \mathbf N$ over $A$. Identify~$\mathbf M_0$ with its image under this elementary embedding.
If $b\in M_0$, then we are done, so suppose $b\notin M_0$. Since $\mathbf N$ is $\eta_1$ and $M_0$ is short,
we get a~$c\in N\setminus M_0$ realizing the same cut in $M_0$ as $b$, and thus $\tp(b|M_0)=\tp(c|M_0)$ since
$\mathbf M$ is tight, so $c$ realizes $p$.
\end{proof}

\subsection*{Proof of the main theorem}
We now show the main result of this paper:

\begin{theorem}\label{thm:mainthm}
Let $K$, $L$ be moderate $\eta_1$-ordered closed  $H$-fields with small derivation and common constant field $\R$. Then~$K\cong L$. 
\end{theorem}

\noindent
Towards the proof of this theorem let   $\mathcal L=\mathcal L^{\iota}_{\HLO}$ be the language of $\HLO$-fields. 
Each
closed $H$-field  has a unique expansion to a $\HLO$-field. Let~$\mathcal L_{\R}$ be the expansion
of~$\mathcal L$ by names for the elements of $\R$. View
$\HLO$-fields whose constant field extends $\R$ as $\mathcal L_{\R}$-structures in the natural way.
Let $T$ be the $\mathcal L_{\R}$-theory of closed $\HLO$-fields with small derivation and constant field extending $\R$ (so~$T\supseteq T_{\HLO}^{\operatorname{nl},\iota}$).
By [ADH, 16.0.1], $T$ has QE; moreover:

\begin{lemma} $T$ is complete and atomistic.
\end{lemma}
\begin{proof}
Consider the $H$-field $F:=\R(x)$ where $x'=1$ and $x\succ 1$.
Since $F$ is grounded, it expands uniquely to a $\HLO$-field $\mathbf F$.
Let $\mathbf K\models T$. Since $K$ is closed with small derivation and $C\supseteq\R$, from [ADH, 10.2.2, 10.5.11] we obtain 
an embedding~$F\to K$ over $\R$, which is even an embedding $\mathbf F\to\mathbf K$
of $\mathcal L_{\R}$-structures.
Thus~$T$ is complete by~[ADH, B.11.7].
Together with the remark after Theorem~\ref{thm:nl closure constructible}, this implies the rest.
\end{proof}

\begin{lemma}\label{lem:tight}
Let $\mathbf L\models T$ have constant field $\R$ and
$\mathbf K\preceq\mathbf L$. Let also $f\in L\setminus K$ and $g$ be an element of
an elementary extension $\mathbf M$ of $\mathbf K$ realizing the same cut in~$K$ as $b$.
Then $\tp(f|K)=\tp(g|K)$.
\textup{(}In particular, $\mathbf L$ is tight.\textup{)}
\end{lemma}
\begin{proof}
Note that $K$ has constant field $C=\R$.
Now by [ADH, 16.1.3], the $H$-subfield~$K\<f\>$ of $L$ is $\upo$-free, and 
from [ADH, 16.1.5] we obtain an $H$-field embedding~$i\colon K\<f\>\to M$ over~$K$ with $i(f)=g$
Thus $K\<f\>$ has a unique expansion~$\mathbf K\<f\>$  to a $\HLO$-field, and $i$ is an embedding $\mathbf K\<f\>\to\mathbf M$ of $\mathcal L_{\R}$-structures.
By QE and~[ADH, B.11.6], this yields $\tp(f|K)=\tp(g|K)$.
\end{proof}

\noindent
Let now $K$, $L$ be as in Theorem~\ref{thm:mainthm}, and let $\mathbf K$, $\mathbf L$
 be their unique expansions to $\HLO$-fields. By Lemma~\ref{lem:moderate closed} and~\ref{lem:tight}, respectively,
 the $\mathcal L_{\R}$-structures $\mathbf K$, $\mathbf L$ are strongly moderate and tight.
Thus $\mathbf K\cong\mathbf L$ by Theorem~\ref{thm:ast}. \qed

\medskip
\noindent
In particular,  also using Lemma~\ref{lem:No(omega1) moderate} and the remark before   it, we see that~$\No(\omega_1)$ is up to isomorphism the only   moderate closed $\eta_1$-ordered $H$-field with small derivation and constant field $\R$. This gives the main theorem from the introduction. Also using 
the remarks before Corollary~\ref{cor:7.8} and
Corollary~\ref{cor:embed moderate into Hardy}, we obtain:

\begin{cor}
Let $M$ be a maximal Hardy field. Then there is an $H$-field embedding $\No(\omega_1)\hookrightarrow M$, and
there is an $H$-field isomorphism $\No(\omega_1)\xrightarrow{\, \cong\, } M$ iff $M$ is moderate.
Likewise with ``maximal smooth'' or ``maximal analytic'' instead of ``maximal''.
\end{cor}

\appendix

\section{Constructible Models}\label{app:cons}

\noindent
In this first appendix, after recalling some general
 definitions and facts, we give a criterion for the existence
of constructible models.  For model theoretic terminology and notation we follow [ADH, Appendix B]. 
In both appendices~$\mathcal L$ is a (one-sorted) language,
$\mathbf M=(M;\dots)$  ranges over
$\mathcal L$-structures, and $A$, $B$, $C$ over parameter sets in $\mathbf M$. 
Throughout, $x=(x_1,\dots,x_m)$ and~$y=(y_1,\dots,y_n)$ are disjoint  multivariables, and  $v$ a single variable distinct from~$x_1,\dots,x_m,y_1,\dots,y_n$. 
 We abbreviate~$A\cup B$ by $AB$, and
given $a\in M_x$, $b\in M_y$ we let $ab:=(a,b)\in M_{x,y}=M_x\times M_y$ and
 $aB=Ba:=\{a_1,\dots,a_m\}\cup B$ where~$a=(a_1,\dots,a_m)$.
We write~$\Phi=\Phi(x)$ to indicate that
$\Phi$ is a set of $(\mathcal L,x)$-formulas.

\subsection*{Isolated types}
Equip the set~$\operatorname{S}_x(A)=\operatorname{S}_x^{\mathbf M}(A)$ of complete $x$-types over $A$ with its Stone topology [ADH, p.~765]:
its basic open sets are the sets
$$\<\varphi\>:=\big\{p\in \operatorname{S}_x(A):\varphi\in p\big\}\quad\text{ with
$\varphi=\varphi(x)$.}$$
This makes $\operatorname{S}_x(A)$ into a compact hausdorff space. 
Each set $\<\varphi\>$ is clopen, and a subset of $\operatorname{S}_x(A)$ is closed iff it is of the form~$\< \Phi\> := \bigcap \big\{ \<\varphi\> : \varphi\in\Phi \big\}$ where~$\Phi=\Phi(x)$ is a set of $\mathcal L_A$-formulas.
If the choice of $x=(x_1,\dots,x_m)$ is irrelevant, we also write~$\operatorname{S}_m(A)$ instead of  $\operatorname{S}_x(A)$. 
For a type~$p\in\operatorname{S}_x(A)$ and  an $\mathcal L_A$-formula $\varphi(x)$, the following are equivalent:
\begin{enumerate}
\item $\langle \varphi\rangle = \{p\}$;
\item  
for each $\mathcal L_A$-formula $\psi(x)$ we have~$\psi\in p$ iff $\mathbf M_A\models \varphi\to\psi$;
\item $\varphi\in p$, and for each $\mathcal L_A$-formula $\psi(x)\in p$ we have $\mathbf M_A\models \varphi\to\psi$.
\end{enumerate}
One says that $p$  is {\it isolated}\/  by $\varphi$, or $\varphi$ {\it isolates $p$}\/, if one of these conditions holds.
For example, if $\varphi(x)$ is an $\mathcal L_A$-formula with $\varphi^{\mathbf M}=\{b\}$, then 
$\varphi$ isolates $\operatorname{tp}(b|A)$.
 For $m=0$ the space $\St_x(A)=\St_0(A)$ has only one point, namely $\Th(\mathbf M_A)$, and any sentence of $\Th(\mathbf M_A)$ isolates it.
We also say that $p\in\operatorname{S}_x(A)$ is {\it isolated}\/ if $p$ is isolated by some $\mathcal L_A$-formula~$\varphi(x)$;
equivalently (see \cite[4.1.11]{Marker}), $\{p\}$ is an open subset of $\operatorname{S}_x(A)$.
Each isolated~$p\in\operatorname{S}_x(A)$ is realized in
every model of $\operatorname{Th}(\mathbf M_A)$.  If~$b\in M_x$ is definable over~$A$ in $\mathbf M$, then~$\operatorname{tp}(b|A)$ is isolated.
For the following two facts see \cite[4.2.9, 4.2.21, 4.5.11]{Marker}.

\begin{lemma}[Transitivity of isolation]\label{lem:isolation trans}
Let $b\in M_x$, $c=(c_1,\dots,c_n)\in M_y$. Then
$$\text{$\operatorname{tp}_{x,y}(bc|A)$ is isolated}\quad\Longleftrightarrow\quad\text{
$\operatorname{tp}_x(b|Ac)$ and $\operatorname{tp}_y(c|A)$ are isolated.}$$
\end{lemma}
\begin{proof} For $\Rightarrow$, suppose  $\varphi(x,y)$ isolates $\tp(bc|A)$. Then
$\varphi(x,c)$ isolates $\tp(b|Ac)$ and~$\exists x \varphi$ isolates $\tp(c|A)$. For $\Leftarrow$, suppose  $\varphi(x,y)$, $\theta(y)$ are $\mathcal L_A$-formulas such that~$\varphi(x,c)$ isolates $\tp(b|Ac)$ and $\theta$ isolates $\tp(c|A)$. Then~$\varphi\wedge \theta$ isolates $\tp(bc|A)$.
\end{proof}

\begin{cor}\label{cor:transitivity of isolation} 
Suppose $A\subseteq C$ and   for every  $y$ and $c\in C_y$, the type~$\operatorname{tp}_y(c|A)$  is isolated.
Let $b\in M_x$ be such that  $\operatorname{tp}_x(b|C)$ is isolated.
Then $\operatorname{tp}_x(b|A)$ is also isolated.
\end{cor}
\begin{proof} Take an $\mathcal L_A$-formula $\varphi(x,y)$ and  $c\in C_y$ such that $\varphi(x,c)$ isolates $\tp(b|C)$. Then
$\varphi(x,c)$ isolates $\tp(b|Ac)$, so Lemma~\ref{lem:isolation trans} gives an $\mathcal L_A$-formula $\psi(x,y)$ that isolates $\tp(bc)|A$. Then
$\exists y \psi$ isolates $\tp(b|A)$.
\end{proof}

\subsection*{Atomic  and prime structures}
One calls $\mathbf M$   {\it atomic}\/ over $A$ if $\operatorname{tp}_x(b|A)$  is isolated for every  $x$ and $b\in M_x$.  

\begin{lemma}\label{lem:atomic=>isolated dense}
Suppose $\mathbf M$ is atomic over $A$. Then for each $x$, the set of isolated types in $\operatorname{S}_x(A)$ is dense
in $\operatorname{S}_x(A)$.
\end{lemma}
\begin{proof}
Let $\varphi(x)$ be an $\mathcal L_A$-formula such that   $\langle\varphi\rangle\ne\emptyset$. Then we have $b\in M_x$ with~$\mathbf M_A\models\varphi(b)$, so $\operatorname{tp}_x(b|A)\in\langle\varphi\rangle$ is isolated. 
\end{proof}

\noindent
We also say that $\mathbf M$ is {\it prime}\/ over $A$ if 
$\mathbf M_A$ is a prime model of $\operatorname{Th}(\mathbf M_A)$ (see~[ADH, p.~768]), that is,
for every $\mathcal L$-structure $\mathbf N$,
every  elementary map $A\to N$ extends to an elementary embedding $\mathbf M\to\mathbf N$.
We say that $\mathbf M$ is atomic   if $\mathbf M$ is atomic  over~$\emptyset$; similarly with ``prime'' instead of ``atomic''.
Thus $\mathbf M$ is atomic over $A$ iff~$\mathbf M_A$ is atomic, and likewise with 
``prime'' instead of ``atomic''.
By L\"owenheim-Skolem~[ADH, B.5.10],  if $\mathbf M$ is prime over $A$, then
$\abs{A}\le\abs{M}\le\max\!\big\{\abs{A},\abs{\mathcal L}\big\}$. 
If~$\mathbf M$ is atomic, then so is each elementary substructure of $\mathbf M$; likewise with ``prime'' instead of ``atomic''. In particular, if $T$ is a complete $\mathcal L$-theory with an atomic model, then  
each  prime model of $T$ is atomic.
It is also easy to see that if~$\mathbf M$ is countable and atomic, then $\mathbf M$ is prime.  
The converse holds if $\mathcal L$ is countable (cf.~\cite[4.2.8]{Marker}).
In the case of  countable $\mathcal L$ we also have 
a useful criterion for the existence of atomic models
(see \cite[4.2.10]{Marker}):

\begin{prop}\label{prop:4.2.10}
Suppose $\mathcal L$ is countable. Then $\operatorname{Th}(\mathbf M)$  has an atomic model iff
 for each $m$, the set of isolated points in $\operatorname{S}_m^{\mathbf M}(\emptyset)$ is dense in it.
\end{prop}

\noindent
As to uniqueness of prime models, we have (see \cite[4.2.16]{Marker}):

\begin{prop}
Suppose $\mathcal L$ is countable, and let $\mathbf N$ be an $\mathcal L$-structure. If~$\mathbf M$,~$\mathbf N$ are prime and $\mathbf M\equiv\mathbf N$, then $\mathbf M\cong\mathbf N$.
\end{prop}

\noindent
Uniqueness of prime models of complete $\mathcal L$-theories in the case of   uncountable $\mathcal L$ is more subtle; the analogue of the previous proposition holds
for   {\em constructible}\/ models, as we recall next.

\subsection*{Constructible structures}
Let $\alpha$, $\beta$, $\lambda$ range over ordinals.
Let~$(a_\alpha)_{\alpha<\lambda}$ be a sequence of elements of~$M$. For~$\alpha\leq\lambda$, set $A_{<\alpha}:=A\cup\{a_\beta : \beta<\alpha\}$. 
We call~$(a_\alpha)$  a {\it construction over $A$}\/~(in~$\mathbf M$)  if 
 $\operatorname{tp}_v(a_\alpha|A_{<\alpha})$  is isolated, for each~$\alpha < \lambda$.
(Then~$(a_\alpha)$  is also a construction over $A_{<\beta}$, for each~$\beta\leq\lambda$.)
If $A\subseteq B$, then a {\it construction of~$B$ over $A$}\/ (in~$\mathbf M$) 
is a construction over $A$ as above with~$A_{<\lambda}=B$;
we say that~$B$ is {\it constructible over $A$}\/ (in~$\mathbf M$) if there is  construction of~$B$ over~$A$.
   For example, 
  with~$\operatorname{dcl}(A)=\operatorname{dcl}_{\mathbf M}(A)$ denoting the definable closure of $A$ in $\mathbf M$,  if~$A\subseteq B\subseteq \dcl(A)$, then $B$ is constructible over $A$.
If $A\subseteq B\subseteq C$ where~$B$ is constructible over $A$ and~$C$ is constructible over $B$, then $C$ is constructible over $A$.
We recall some other well-known facts:

\begin{lemma}\label{lem:constr=>atomic}
If $B$ is constructible over $A$, then for all $b\in B_x$, the type~$\operatorname{tp}_x(b|A)$  is isolated.
\end{lemma}
\begin{proof}
Let~$(a_\alpha)_{\alpha<\lambda}$ be a construction of $B$ over $A$.
By   induction on $\alpha\leq\lambda$ we show that 
for all $x$ and~$b\in (A_{<\alpha})_x$, the type $\operatorname{tp}(b|A)$  is isolated.
This is clear for~${\alpha=0}$, since~${A_{<0}=A}$. Suppose~$0<\alpha\leq\lambda$, and the claim holds
for all $\beta<\alpha$ in place of $\alpha$.
If $\alpha$ is a limit, then the claim holds obviously.   So suppose $\alpha=\beta+1$ is a successor. We can reduce to the case where $m\ge 1$ and $b_1,\dots,b_{m-1}\in A_{<\beta}$, $b_m=a_{\beta}$.
Let~$\varphi(v)$ be an $\mathcal L_{A_{<\beta}}$-formula isolating~$\operatorname{tp}_v(a_{\beta}|A_{<\beta})$.
Then the $\mathcal L_{A_{<\beta}}$-formula 
$$x_1=b_1\wedge\cdots\wedge x_{m-1}=b_{m-1}\wedge\varphi(x_m)$$
 isolates $\operatorname{tp}_x(b|A_{<\beta})$. Then $\operatorname{tp}(b|A)$  is isolated by the inductive hypothesis and 
Corollary~\ref{cor:transitivity of isolation}.
\end{proof}

%\begin{cor}\label{cor:constr=>atomic}
%Let $(a_\alpha)_{\alpha<\gamma}$ be an $A$-construction of $B$ and $b\in B$. Then $(a_\alpha)$ is also an $Ab$-construction of $B$.
%\end{cor}
%\begin{proof}
%Let $\beta<\gamma$. Then  $(a_\alpha)$   is an $A_{<\beta}$-construction of~$B$, so by Lemma~\ref{lem:constr=>atomic}, the type $\operatorname{tp}(a_\beta, b|A_{<\beta})$ is isolated, hence by Lemma~\ref{lem:isolation trans}, so is~$\operatorname{tp}(a_\beta|A_{<\beta}b)$. It remains to note that $A_{<\beta}b=(Ab)_{<\beta}$.
%\end{proof}

\begin{lemma}\label{lem:constructiblemap} Let $B\supseteq A$ be constructible over $A$ and $f\colon A\to N$ an elementary map into an $\mathcal L$-structure $\mathbf N$. Then $f$ extends to an elementary map $B\to N$ into~$\mathbf{N}$.
\end{lemma} 
\begin{proof} Let $(a_\alpha)_{\alpha<\lambda}$ be  a construction of $B$ over $A$. By induction on $\alpha\leq \lambda$ we construct an extension of $f$ to an elementary map $f_\alpha\colon A_{<\alpha}\to N$
such that~$f_\alpha$ extends~$f_\beta$ whenever $\beta<\alpha\le \lambda$.
For $\alpha=0$ we take  $f_0:=f$.
If $0<\alpha\leq \lambda$ is a limit ordinal,
we let $f_\alpha$ be the common extension of the $f_\beta$ with $\beta<\alpha$ to a map~$A_{<\alpha} = \bigcup_{\beta<\alpha} A_{<\beta}\to N$.
Now suppose $\alpha=\beta+1$.
Then~$A_{<\alpha}=A_{<\beta}\cup\{a_\beta\}$, and
we may assume $a_\beta\notin A_{<\beta}$: otherwise, take $f_{\alpha}:=f_\beta$.
Now $p:=\operatorname{tp}_v(a_\beta|A_{<\beta})$ is isolated, and since $f_\beta$ is elementary, the image
$$f_\beta(p)=\big\{ \varphi\big(v,f_{\beta}(a)\big):\ \text{$\varphi(v,x)$ an $\mathcal L$-formula, $a\in (A_{<\beta})^m$, $\varphi(v,a) \in p$}\big\}$$
of $p$ under $f_\beta$ is also isolated, and hence realized in $\mathbf N$.  
Let $b\in N$ realize $f_\alpha(p)$ in~$\mathbf N$, and extend $f_\beta$ to $f_\alpha\colon A_{<\alpha}\to N$  
by $f_\alpha(a_\alpha):=b$; then $f_\alpha$ is elementary.
\end{proof} 

\noindent
We call $\mathbf M$   {\it constructible over $A$}\/   if its underlying set~$M$ is con\-structible over~$A$.
  Instead of ``constructible over $\emptyset$'' we also just say that ``{\it con\-struc\-tible}\/''.  
If $\mathbf M$ is constructible over $A$, then by Lemma~\ref{lem:constr=>atomic},~$\mathbf M$ is atomic over~$A$.  Moreover, by Lemma~\ref{lem:constructiblemap}: 
 
\begin{cor}\label{cor:constructible=>prime}
If $\mathbf M$ is constructible over $A$, then $\mathbf M$ is prime over $A$.
\end{cor}

\noindent
We call~$A$   {\it constructibly closed}\/ (in $\mathbf M$) if 
there is no $b\in M\setminus A$ such that~$\operatorname{tp}(b|A)$ is isolated.
Then $A$ is definably closed in~$\mathbf M$.  Moreover:

\begin{lemma}\label{lem:isolated dense=>constructible}
Suppose $A$ is constructibly closed and  the set of isolated points of~$\operatorname{S}_1(A)$ is dense in $\operatorname{S}_1(A)$. Then $A$ underlies an elementary substructure of $\mathbf M$.
\end{lemma}
\begin{proof}
We use  the Tarski-Vaught Test [ADH, B.5.8]. Let $\varphi(v)$ be an $\mathcal L_A$-formula such that $\mathbf M\models\exists v\varphi$; it is enough to find $a\in A$ such that $\mathbf M\models\varphi(a)$. Let~$p\in\langle\varphi\rangle$ be isolated, and take~$a\in M$ realizing $p$. Since $A$ is constructibly closed in~$\mathbf M$, we have~$a\in A$, so $a$ does the job.
\end{proof}

\begin{cor}\label{cor:T atomic}
For any given  $\mathbf M$ \textup{(}and $A$ ranging over parameter sets in $M$ as usual\textup{)}, the following are equivalent:
\begin{enumerate}
\item[\rm{(i)}] for every   $A$, the set of isolated points of $\operatorname{S}_1(A)$ is dense in $\operatorname{S}_1(A)$;
\item[\rm{(ii)}] for every  $A$ there is an $\mathbf N\preceq\mathbf M$ with $A\subseteq N$ that is con\-struc\-tible over $A$;
\item[\rm{(iii)}] same as \textup{(ii)} with ``constructible over $A$'' replaced by ``atomic over $A$ and prime over $A$'';
\item[\rm{(iv)}] same as \textup{(ii)} with  ``constructible over $A$'' replaced by ``atomic  over $A$''.
\end{enumerate}
\end{cor}
\begin{proof} Transfinite recursion yields an injective construction $(a_\alpha)_{\alpha< \lambda}$ over $A$ in $M$ that cannot be extended to an injective  construction $(a_\alpha)_{\alpha< \lambda+1}$ over $A$ in $M$. 
This yields a parameter set  $N:=A_{<\lambda}\subseteq M$ with~$A\subseteq N$ which is constructible over~$A$ and constructibly closed.  Assume (i). Then by Lem\-ma~\ref{lem:isolated dense=>constructible}, $N$ underlies
an~$\mathbf N\preceq\mathbf M$ which is constructible over $A$.
This proves (i)~$\Rightarrow$~(ii). Corollary~\ref{cor:constructible=>prime} and the remark before it yield
(ii)~$\Rightarrow$~(iii),  
(iii)~$\Rightarrow$~(iv) is trivial, and~(iv)~$\Rightarrow$~(i) holds by Lemma~\ref{lem:atomic=>isolated dense}.  \end{proof}

\noindent
Let $T$ be a complete $\mathcal L$-theory. 
Following \cite[1.13]{Baldwin}, we call $T$  {\it atomistic}\/ if for all~$\mathbf M\models T$ and $A$,
the equivalent conditions in the previous corollary hold. Note that if $T=\Th(\mathbf M)$ is atomistic, then
$\Th(\mathbf M_A)$ is also atomistic for each $A$.
For example, the   $\mathcal L_{\operatorname{OR}}$-theory $\operatorname{RCF}$ is atomistic.
 If $\mathcal L$ is countable and $T$ is $\omega$-stable,
then $T$ is atomistic: see \cite[1.14]{Baldwin} or \cite[4.2.20]{Marker}.

\medskip
\noindent
The following  uniqueness theorem justifies the interest in constructible structures:

\begin{theorem}[Ressayre] \label{thm:Ressayre}
Let $\mathbf N$ be an $\mathcal L$-structure with $\mathbf M\equiv\mathbf N$, and suppose
both~$\mathbf M$, $\mathbf N$ are constructible. Then $\mathbf M\cong\mathbf N$. 
\end{theorem}

\noindent
We give a proof of a more general fact in the  appendix below; see also \cite[6.4.5]{Marker}.
 Applying  Theorem~\ref{thm:Ressayre} to
the $\mathcal L_A$-structure $\mathbf M_A$  yields:

\begin{cor}\label{cor:Ressayre}
If $\mathbf N$ is an $\mathcal L$-structure such that $A\subseteq N$ and~$\mathbf M_A\equiv\mathbf N_A$, and both $\mathbf M$ and $\mathbf N$ are constructible over $A$, then $\mathbf M$ and $\mathbf N$ are isomorphic over $A$.
\end{cor}

\noindent
We say that $\mathbf M$ is {\it minimal}\/ over $A$ if $\mathbf M$ is its only elementary substructure
whose underlying set contains $A$. Instead of ``minimal over $\emptyset$'' we just say ``minimal''.
The following lemma is obvious:

\begin{lemma}
If $\mathbf M$ is minimal and $\mathbf N$ is a prime $\mathcal L$-structure with $\mathbf M\equiv\mathbf N$, then~$\mathbf M\cong\mathbf N$.
\end{lemma}

\noindent
In view of Corollary~\ref{cor:constructible=>prime} this yields:

\begin{cor}\label{cor:minimal}
If $\mathbf M$ is minimal over $A$ and some $\mathcal L$-structure $\mathbf N$ with $A\subseteq N$  and $\mathbf M_A\equiv\mathbf N_A$   is constructible over $A$, then
$\mathbf M$ is also  constructible over $A$.
\end{cor}

\begin{example}
We consider differential fields as $\mathcal L_\der$-structures where $\mathcal L_\der=\{0,1,{-},{+},{\cdot},\der\}$ is the language of
differential rings as in [ADH, 4.7]. Let $K$ be a differential field. A differential closure of   $K$ is nothing but a differentially closed field  extension of~$K$   which is prime over $K$. (This is with respect to the $\mathcal L_\der$-theory of differentially closed fields, which is complete and admits QE.) 
Any differential closure of $K$ is constructible over $K$. (See  \cite[6.4.2, 6.4.7]{Marker} for a proof of this fact in a more general model theoretic setting.) 
Hence by Corollary~\ref{cor:Ressayre}, any two differential closures of~$K$
are isomorphic over $K$.  However, in general, the differential closure of $K$ is not
minimal over $K$. (See~\cite{MMP} for an exposition.)
\end{example}

\noindent
The existence of sufficiently many prime  elementary substructures
forces   the existence of constructible elementary substructures, as we   show next.

\subsection*{Constructible elementary substructures}
{\it In this subsection $\mathcal L$ is countable.}\/
Then the set of isolated points in $\operatorname{S}_1(A)$ not being dense in it enjoys  a ``downward L\"owenheim-Skolem'' property:

\begin{prop}[Laskowski] \label{prop:Laskowski}
Suppose  the set of isolated points of~$\operatorname{S}_1(A)$ is not dense in $\operatorname{S}_1(A)$.
Then for some countable $B\subseteq A$, the set of isolated points of $\operatorname{S}_1(B)$ is not dense in 
$\operatorname{S}_1(B)$.
\end{prop}

\begin{proof}
Take an   $\mathcal L_A$-formula $\varphi(v)$  
such that $\<\varphi\>\subseteq\operatorname{S}_1(A)$ is nonempty and does not contain an isolated point.  

Take a finite set $A_0\subseteq A$  such that~$\varphi$ is an $\mathcal L_{A_0}$-formula.
By recursion on $k\in\N$ we construct countable  $A_k\subseteq A$
such that if $k\ge 1$, then $A_{k-1}\subseteq A_k$ and no  
$\mathcal L_{A_{k-1}}$-formula $\psi(v)$ with $\psi^{\mathbf M}\subseteq\varphi^{\mathbf M}$
isolates a type in $\operatorname{S}_1(A_k)$.

Let~${k\ge 1}$ and let a countable set $A_{k-1}\subseteq A$ be given. 
Let an $\mathcal L_{A_{k-1}}$-formula~$\psi(v)$ be  such that~$\emptyset\ne\psi^{\mathbf M}\subseteq\varphi^{\mathbf M}$.
Then~$\psi$ does not isolate  a type in $\operatorname{S}_1(A)$. This gives
an $\mathcal L_A$-formula $\theta_\psi(v)$ such that both~$(\psi\wedge\theta_\psi)^{\mathbf M}$ and~$(\psi\wedge\neg\theta_\psi)^{\mathbf M}$ are nonempty. 
Since there are only countably many such $\psi$, we obtain a countable parameter set~$A_k$ 
such that~$A_{k-1}\subseteq A_k\subseteq A$ and
each $\theta_\psi$ is an $\mathcal L_{A_k}$-formula. Then no  
$\mathcal L_{A_{k-1}}$-formula~$\psi(v)$ with~$\psi^{\mathbf M}\subseteq\varphi^{\mathbf M}$
isolates a type in $\operatorname{S}_1(A_k)$.

Now   $B:=\bigcup_k A_k\subseteq A$  is a countable parameter set, $\varphi$ is an $\mathcal L_B$-formula,
and no
$\mathcal L_B$-formula $\psi(v)$ with $\psi^{\mathbf M}\subseteq\varphi^{\mathbf M}$ isolates a type
in $\operatorname{S}_1(B)$. Thus  $\<\varphi\>\subseteq\operatorname{S}_1(B)$ does not contain an isolated point. 
\end{proof}

\begin{cor}\label{cor:Laskowski}
Suppose for each countable $B$, some  elementary substructure of~$\mathbf M$ containing $B$ is prime over $B$.
Then for each $A$ there exists an $\mathbf N\preceq\mathbf M$ with~$A\subseteq N$  such that $\mathbf N$  is constructible over~$A$.
\end{cor}

\begin{proof}
By (i)~$\Rightarrow$~(ii) in Corollary~\ref{cor:T atomic} it suffices to show that for each $A$
the set of isolated points of~$\operatorname{S}_1(A)$ is dense in $\operatorname{S}_1(A)$.
Towards a contradiction, suppose $A$ is such that the set of isolated points of~$\operatorname{S}_1(A)$ is not dense in it.
Then Proposition~\ref{prop:Laskowski} yields a countable $B\subseteq A$ such that 
the set of isolated points of $\operatorname{S}_1(B)$ is not dense in it.
Take an~$\mathbf N\preceq\mathbf M$ such that $B\subseteq N$ and $\mathbf{N}$ is prime over $B$.
Then~$N$ is countable and hence $\mathbf N$ is atomic over $B$,
by the remarks before Proposition~\ref{prop:4.2.10},
and so by that proposition, the set of isolated points of $\operatorname{S}_1(B)$ is dense in it: a contradiction.
\end{proof}

\begin{cor} 
Suppose  $\mathbf M$  is minimal over $A$ and for every countable $B$ some  elementary substructure of~$\mathbf M$ containing $B$ is prime over $B$. Then $\mathbf M$  is constructible over $A$.
\end{cor} 
\begin{proof}
Corollary~\ref{cor:Laskowski} yields an 
$\mathbf N\preceq\mathbf M$ such that $A\subseteq N$ and $\mathbf N$ is constructible over $A$.
Then~${\mathbf M_A\equiv\mathbf N_A}$, 
so by Corollary~\ref{cor:minimal}, $\mathbf M$ is also constructible over~$A$.
\end{proof}

\noindent
Suppose for the rest of this subsection that $\mathcal{L}$ has a constant symbol, so for each~$B$ we have  the substructure $\< B \>_{\mathbf M}$ of $\mathbf M$ generated by $B$ (cf.~[ADH, B.3]). 
If $\mathbf M$ is prime over the underlying set of  $\< B \>_{\mathbf M}$,
then $\mathbf M$ is also prime over $B$, since every elementary map $B\to N$ into an $\mathcal{L}$-structure $\mathbf N$
extends uniquely to an elementary map $\< B \>_{\mathbf M}\to N$. Moreover,
if $B$ is countable, then so is $\< B \>_{\mathbf M}$.
This yields a slight sharpening of the previous corollary:

\begin{cor}\label{cor:M A-constructible}
Suppose $\mathbf M$  is minimal over $A$ and
 for each underlying set $B$ of a countable substructure of $\mathbf M$, 
 some  elementary substructure of~$\mathbf M$ containing $B$ is prime over $B$.  Then $\mathbf M$  is constructible over $A$.
\end{cor}

\begin{remark}
In Corollary~\ref{cor:M A-constructible} (and hence also not in Corollary~\ref{cor:Laskowski}, from which it is deduced) we cannot replace
``prime over $B$'' by ``minimal over $B$''.
As an example consider the language $\mathcal L=\{0,{-},{+}\}$ of abelian groups and the additive group of integers construed as an
$\mathcal L$-structure $\mathbf M$ in the natural way. Then $B$ underlies a substructure of $\mathbf M$ 
iff $B=n\Z$ for some $n$. In particular,
$\mathbf M$ is minimal over $\emptyset$. However, by~\cite{BBGK}, $\mathbf M$ is not prime  (whence not constructible) over~$\emptyset$.
\end{remark}

\subsection*{The necessity of countability}
We finish this appendix with another example, also due to Laskowski, 
of a complete theory $T$  in a language of size continuum such that for every 
parameter set $D$ in a
model  of $T$, some model of $T$   is prime over $D$ and minimal   over $D$, but there is no atomic model (hence no constructible model) over $\emptyset$.    
 For this, we let~$G:=\mathbb F_2^{\N}$ and  $$\mathcal L_G:=\{\tau_g:g\in G\}\cup\{U_n:n\ge 0\}$$
where each $\tau_g$ is a unary function symbol and each $U_n$ is a unary relation symbol.
(So $\abs{\mathcal L_G}=2^{\aleph_0}$.)
We let $\mathbf G$ be the $\mathcal L_G$-structure with underlying set $G$,
where each~$\tau_g$ is interpreted by the map $g'\mapsto g+g'$ and each $U_n$ by
$\big\{g:g(n)=0\big\}$.
Here and below we let $g$, $g'$ range over $G$.

\begin{lemma}\label{lem:T_G}
The $\mathcal L_G$-theory $T$ axiomatized by the  universal closures of the following formulas
has quantifier elimination and is complete with   prime and minimal model~$\mathbf G$:
\begin{enumerate}
\item $\tau_g(\tau_{g'}(x)) = \tau_{g+g'}(x)$,
\item $\tau_0(x) = x$,
\item $\tau_g(x)\ne x$ for $g\ne 0$,
\item $U_n(\tau_g(x)) \leftrightarrow U_n(x)$ whenever $g(n)=0$,
\item $U_n(\tau_g(x)) \leftrightarrow \neg U_n(x)$ whenever $g(n)=1$.
\end{enumerate}
\end{lemma}
\begin{proof}
Clearly $\mathbf G\models T$.  Let $\mathbf H$ be any model of $T$. Note that by (1), (2), (3),  each~$\tau_g^{\mathbf H}$ is a permutation of $H$, and
$(g,h)\mapsto \tau_g^{\mathbf H}(h)\colon G\times H\to H$ is a regular left action of the abelian group $G$ on the set $H$.
Moreover, 
\begin{equation}\label{eq:N}
\bigcap_{n\in N} U_n^{\mathbf H} \cap \bigcap_{n\notin N} (H\setminus  U_n^{\mathbf H})\ne\emptyset,\qquad\text{for each $N\subseteq\N$.}
\end{equation}
To see this take any $h\in H$ and define~$g\in G$ by
$g(n)=1$ iff $n\in N$ and $h\notin U_n^{\mathbf H}$, or~$n\notin N$ and $h\in U_n^{\mathbf H}$; then~$\tau_g^{\mathbf H}(h)\in U_n^{\mathbf H}$ iff $n\in N$, by (4), (5).
In particular, taking any $e\in \bigcap_n U_n^{\mathbf H}$, we get an embedding $g\mapsto \tau_n^{\mathbf H}(e)\colon \mathbf G\to\mathbf H$.
We also note:
\begin{equation}\label{eq:NN'}
\bigcap_{n\in N} U_n^{\mathbf H} \cap \bigcap_{n\in N'} (H\setminus  U_n^{\mathbf H})\text{ is infinite,}\qquad
\text{for all finite disjoint $N,N'\subseteq\N$.}
\end{equation}
(This set is nonempty thanks to  \eqref{eq:N}, and if $h$ is any element, then so is $\tau_g^{\mathbf H}(h)$
for every $g$ with $g(n)=0$ for $n\in N\cup N'$, and we have $\tau^{\mathbf H}_g(h)\ne\tau^{\mathbf H}_{g'}(h)$ if $g\ne g'$.)

Next let $\mathbf H_0\subseteq\mathbf H$, $h\in H\setminus H_0$, and $\mathbf H^*$ be an $\abs{H}^+$-saturated  model of $T$ with~$\mathbf H_0\subseteq \mathbf H^*$. Then $H_0\langle h\rangle=H_0\cup\big\{\tau^{\mathbf H}_g(h):g\in G\big\}$.
Now \eqref{eq:NN'} applied to $\mathbf H_0$ in place of $\mathbf H$
and saturation yield an $h^*\in H^*\setminus H_0$ such that
$h^*\in U_n^{\mathbf H^*}$ iff $h\in U_n^{\mathbf H}$.
Then we have an embedding $\mathbf H_0\langle h\rangle\to\mathbf H^*$ over $H_0$
with $h\mapsto h^*$.
Hence $T$ has QE; cf.~[ADH, B.11.10].
\end{proof}

\noindent
Let $\mathbf H\models T$.
By the previous lemma, every substructure of  $\mathbf H$  is    elementary.
In particular, if $D\subseteq H$ is nonempty, then
$\dcl_{\mathbf H}(D)\preceq \mathbf H$.
Hence for each~$D\subseteq H$, some elementary substructure of $\mathbf H$ is prime over $D$ and minimal over $D$.
However, $\mathbf H$ is not atomic  (over~$\emptyset$):
each  $\mathcal L_G$-formula $\varphi(x)$, where~$x$ is a single variable, is
$T$-equivalent to a boolean combination of formulas $U_n(x)$, and by \eqref{eq:N}
this yields that $\varphi$ does not isolate a  type  in $\St_x(\emptyset)$.

\section{The Ressayre-Shelah Theorem}\label{app:RS}

\noindent
Let $\kappa$ be  a regular infinite cardinal. 
In this appendix we prove our extension of the Ressayre-Shelah Theorem about the uniqueness  of
$\kappa$-con\-structible models used in the proof of Theorem~\ref{thm:ast}.  Our exposition is inspired by~\cite{Hyttinen}.
Instead ``of cardinality~$<\kappa$'' we  simply say ``small''.
Since $\kappa$ is regular, if $(S_i)_{i\in I}$ is a family of small sets where $I$ is small, then $\bigcup_{i\in I}S_i$ is also small. 

\begin{notation} For a set $\Phi$ of $\mathcal L$-formulas we denote by~$\bigwedge\Phi$ the set of finite
conjunctions of formulas in $\Phi$. If~$\Phi$ is small, then so 
is~$\bigwedge\Phi$.
If $\Phi(x)$, $\Psi(x)$ are sets of $\mathcal L$-formulas, then $\Phi\models\Psi$
abbreviates: $\Phi\models\psi$ for each $\psi\in\Psi$.
By model theoretic compactness, this is equivalent to: for each $\psi\in\Psi$ there is some
$\varphi\in\bigwedge\Phi$ with $\models \varphi\to\psi$. If~$A\subseteq B$, then for $p\in\St_x(B)$ we let $p|_A$ be the set of $\mathcal L_A$-formulas~$\varphi\in p$; then~$p|_A\in\St_x(A)$, and the map $p\mapsto p|_A\colon \St_x(B)\to\St_x(A)$ is continuous and onto.
\end{notation}

\subsection*{$\kappa$-isolated types}
For a type~$p\in\operatorname{S}_x(A)$ and  a set $\Phi(x)$ of $\mathcal L_A$-formulas, the following are equivalent:
\begin{enumerate}
\item $\langle \Phi\rangle = \{p\}$;
\item  
for each $\mathcal L_A$-formula $\psi(x)$ we have~$\psi\in p$ iff $\Th(\mathbf M_A)\cup\Phi \models \psi$;
\item $\Phi\subseteq p$ and $\Th(\mathbf M_A)\cup\Phi \models  p$;
\item $\Phi\subseteq p$, and for each  $\psi\in p$ there is a     $\varphi\in\bigwedge\Phi$    with 
$\mathbf M_A \models \varphi\to \psi$.
\end{enumerate}
One says that $p$  is {\it isolated}\/  by $\Phi$, or $\Phi$ {\it isolates $p$}\/, if one of these conditions holds.
Note that if $p$ is isolated by $\Phi$, then $p$ is also isolated by $\bigwedge\Phi$. Thus $p$  is isolated iff it is isolated by some finite $\Phi\subseteq p$.
If $\Phi\subseteq\Psi\subseteq p$ and~$p$ is isolated by $\Phi$, then $p$ is also isolated by $\Psi$.

\begin{definition}
Let $A_0\subseteq A$ and $p\in\operatorname{S}_x(A)$. We say that $p$ is {\it $\kappa$-isolated over $A_0$}\/ if it is isolated by some small set $\Phi(x)$ of $\mathcal L_{A_0}$-formulas.
Thus 
$$\text{$p$ is $\kappa$-isolated over $A_0$}\ \Longleftrightarrow\ 
\begin{cases}& \parbox{21em}{there is a small   $\Phi\subseteq p|_{A_0}$  
such that for each~${\psi\in p}$ there is a~${\varphi\in\bigwedge\Phi}$ with~${\mathbf M_A\models\varphi\to\psi}$.}
\end{cases}$$
\end{definition}

\noindent
If  $p$ is $\kappa$-isolated over~$A_0$ and $A_0\subseteq A_1\subseteq A$, 
then
$p$ is also $\kappa$-isolated over $A_1$, and~$p|_{A_1}$ is $\kappa$-isolated over $A_0$. 
Moreover, if $p$ is $\kappa$-isolated over~$A_0$, then it is $\kappa_1$-isolated over $A_0$
for each regular cardinal~$\kappa_1\ge\kappa$.
We  say that $p$ is {\it $\kappa$-isolated}\/ if it is $\kappa$-isolated over some $A_0\subseteq A$
(which we can choose to be small).
In particular,  $p$  is $\aleph_0$-isolated iff it is isolated. 
We also  say   that $p$ is {\it isolated over $A_0$}\/ if it is isolated by $p|_{A_0}$.
If $p$ is $\kappa$-isolated over~$A_0$, then $p$ is isolated over $A_0$.
Conversely, if $p$ is isolated
over $A_0$ and~$\kappa>\abs{\mathcal L_{A_0}}$, then~$p$ is $\kappa$-isolated over $A_0$.

\begin{lemma}\label{lem:I--IV} 
Let $b=(b_1,\dots,b_m)\in M^m$ and $A_0\subseteq A$. Then:
\begin{enumerate}
\item[\rm(i)]
if $b\in (A_0)^m$, then $\tp(b|A)$ is $\aleph_0$-isolated over $A_0$;
\item[\rm(ii)]
if $\tp(b|A)$ is $\kappa$-isolated over $A_0$ and $b'=(b_1',\dots,b_m')$ with $\{b_1,\dots,b_m\}=\{b_1',\dots,b_m'\}$, then $\tp(b'|A)$
is also $\kappa$-isolated over $A_0$; and
\item[\rm(iii)]
for $c\in M^n$, if $\tp(bc|A)$ is $\kappa$-isolated over $A_0$, then so is $\tp(c|A)$.
\end{enumerate}
\end{lemma}
\begin{proof}
For (i) note that if $b\in (A_0)^m$, then  
$\tp_x(b|A)$ is isolated by the $\mathcal L_{A_0}$-formula~$x_1=b_1\wedge\cdots\wedge x_m=b_m$. Part (ii) is clear.
To show (iii), let $c\in M^n$ and~$\Phi(x,y)$ be a small set of $\mathcal L_{A_0}$-formulas
 isolating  $\tp_{x,y}(bc|A)$, where we may assume~$\Phi$ to be closed under conjunction.
Let $\Phi_c(y)$ be the set of all $\mathcal L_{A_0}$-formulas of the form~$\exists x\,\varphi$ where $\varphi\in\Phi$;
then $\abs{\Phi_c}<\kappa$.
We show that~$\Phi_c$ isolates $\tp_y(c|A)$:
clearly~$\Phi_c\subseteq \tp(c|A)$; moreover, if $\psi\in \tp_y(c|A)$, then $\psi\in \tp_{x,y}(bc|A)$ and thus
there is a~$\varphi\in\Phi$ with $\mathbf M_A\models\varphi\to\psi$,
whence $\mathbf M_A\models(\exists x\varphi)\to\psi$.
\end{proof}

\noindent
We also say that {\it $\tp(B|A)$ is $\kappa$-isolated}\/ (over $A_0$)
if  for each $x$ and $b\in B_x$, the type~$\tp_x(b|A)$ is $\kappa$-isolated (over $A_0$).

\begin{lemma}\label{lem:V}
Let $b\in M_x$, and  suppose  
$\tp(bC|A)$ is $\kappa$-isolated over $A_0\subseteq A$ where~$C$ is small. Then $\tp_x(b|AC)$ is $\kappa$-isolated over $A_0C$.
\end{lemma}
\begin{proof}
For each $y$ and $c\in C_y$ we have a small $\Phi_c\subseteq\tp(bc|A_0)$ isolating $\tp(bc|A)$, where we may assume $\Phi_c$ to be closed under conjunction. 
Let $\Phi$ be the union of all the sets of $\mathcal L_{A_0C}$-formulas $\Phi_c(x,c)$ where $c$ ranges over elements of~$C_y$, for varying~$y$.
Then $\Phi$ is small, and $\Phi\subseteq\tp(b|A_0C)$.
Now let~$\psi\in\tp(b|AC)$, and take~$y$, $c\in C_y$, and an $\mathcal L_A$-formula $\theta(x,y)$
with $\psi=\theta(x,c)$. Then $\theta\in\tp(bc|A)$, so we get a $\varphi\in\Phi_c$ such that $\mathbf M_A\models\varphi\to\psi$,
and thus~$\mathbf M_{AC}\models \varphi(x,c)\to\psi$ where~$\varphi(x,c)\in\Phi_c$.
\end{proof}

\noindent
Given $b,b'\in M_x$ we write  $b\equiv_A b'$ instead of $\tp_x(b|A)=\tp_x(b'|A)$.
If $\mathbf M$ is~$\abs{A}^+$-saturated and
strongly $\abs{A}^+$-homogeneous, then $b\equiv_A b'$ iff there is some~$h\in\Aut(\mathbf M|A)$ with $b'=h(b)$.

\begin{lemma}\label{lem:VI} 
Let $b\in M_x$, $c\in M_y$ be such that $\tp(b|A)$ is  $\kappa$-isolated over~$A_0\subseteq A$ and
$\tp(c|Ab)$ is  isolated over $A$.
Then $\tp(b|Ac)$ is $\kappa$-isolated over $A_0$.
\end{lemma}
\begin{proof}
Since $\tp(b|A)$ is $\kappa$-isolated over $A_0$, it suffices to show
$\Th(\mathbf M_{Ac})\cup\tp(b|A)\models\tp(b|Ac)$. To see  this 
  arrange that $\mathbf M$ is $\abs{A}^+$-saturated and
strongly $\abs{A}^+$-homo\-geneous.
Let $b'\in M_x$ with $b'\equiv_A b$. Take $c'\in M_y$
with~${b'c\equiv_A bc'}$.
Now~$\Th(\mathbf M_{Ab})\cup\tp(c|A)\models\tp(c|Ab)$,
so $c'\equiv_{Ab}c$. Hence~${b'\equiv_{Ac} b}$.
\end{proof}

\begin{lemma}\label{lem:VII} 
Let $A_0\subseteq A$ and $b\in M_x$ be such that $\tp_x(b|AC)$ 
is $\kappa$-isolated over~$A_0C$
and $\tp(C|A)$ is $\kappa$-isolated over $A_0$.
Then $\tp(bC|A)$ is $\kappa$-isolated over~$A_0$.
\end{lemma}
\begin{proof}
Take a small $\Phi\subseteq\tp_x(b|A_0C)$ isolating
$\tp_x(b|AC)$, and for each $y$ and~${c\in C_y}$   a small $\Psi_c\subseteq\tp_y(c|A_0)$
isolating $\tp_y(c|A)$. As before we may arrange~$\Phi$ and each $\Psi_c$
to be closed under conjunction. Now fix   $y$ and~$c\in C_y$ and consider the type~$\tp_y(bc|A)$. We need to find a small $\Theta\subseteq\tp_{xy}(bc|A_0)$  
isolating $\tp_{xy}(bc|A)$. For this set
$$\Theta:=\big\{ \exists z ( \varphi \wedge \psi  ): 
\varphi(x,d)\in\Phi,\ \psi \in \Psi_{cd}
\big\}.$$
Here $z$ ranges over finite multivariables disjoint from $x$, $y$,  $d$ over tuples in $C_z$,
and~$\varphi(x,z)$,~$\psi(y,z)$ are $\mathcal L_{A_0}$-formulas. Since $\Phi$, $\Psi_{cd}$, $C$ are small,
so is $\Theta$.
Now let~$\delta\in\tp_{x,y}(bc|A)$. Then $\delta(x,c)\in\tp_x(b|AC)$, hence we obtain   $z$, $d$,   $\varphi$ such that~$\varphi(x,d)\in\Phi$ and
$\mathbf M_{AC}\models \varphi(x,d)\to\delta(x,c)$. We claim that
\begin{equation}\label{eq:delta}
\Th(\mathbf M_{A})\cup \Psi_{cd} \cup\{\varphi\}  \models \delta.
\end{equation}
To show this we   arrange that $\mathbf M$ to be $\abs{A}^+$-saturated and strongly $\abs{A}^+$-homo\-geneous. Let $(b',c',d')\in M_{x,y,z}$  realize $\Psi_{cd}\cup\{\varphi\}$.
Then $c'd'\equiv_A cd$, so  using an element of $\Aut(\mathbf M|A)$ we arrange that $c'd'=cd$, and the claim follows.

Now \eqref{eq:delta} and  compactness yield a $\psi\in \Psi_{cd}$
such that~$\theta:=\exists z ( \varphi \wedge \psi  )\in\Theta$ with~$\mathbf M_{A} \models \theta\to\delta$ as required.
\end{proof}

\noindent
The previous lemma (with $A_0=A$) implies a generalization of Corollary~\ref{cor:transitivity of isolation}:

\begin{cor}\label{cor:transitivity of kappa-isolation}
Suppose $A\subseteq C$ and $\operatorname{tp}(C|A)$  is $\kappa$-isolated, and
let $b\in M_x$ be such that  $\operatorname{tp}_x(b|C)$ is $\kappa$-isolated.
Then $\operatorname{tp}_x(b|A)$ is also $\kappa$-isolated.
\end{cor}
 
\noindent
The following is an easy consequence of the definitions:

\begin{lemma}\label{lem:VIII} 
Suppose $(A_\rho)$ is an increasing family of subsets of~$A$ with
$A=\bigcup_{\rho} A_\rho$.
Let~$p\in\St_x(A)$ and suppose we have some $\sigma$ and~$A_{\sigma}'\subseteq A_{\sigma}$   such that~$p|_{A_\rho}\in \St_x(A_{\rho})$
is  isolated over~$A_{\sigma}$, for each~$\rho\ge\sigma$,  and
$p|_{A_{\sigma}}$ is $\kappa$-isolated over $A_{\sigma}'$.
Then $p$ is $\kappa$-isolated over~$A_{\sigma}'$.
\end{lemma}
%\begin{proof} Since each type $p|_{A_\alpha}$ is isolated by $p|_{A_0}$, so is $p$. Since $p|_{A_0}$ is $\kappa$-isolated over $A_0'$, this yields the lemma.
%\end{proof}

\noindent
We   say that $\mathbf M$ is {\it $\kappa$-rich}\/ if for every $A$, each $\kappa$-isolated $p\in\St_v(A)$   is realized in $\mathbf M$.
If $\mathbf M$ is $\kappa$-saturated, then $\mathbf M$ is $\kappa$-rich, and every $\mathcal L$-structure is $\aleph_0$-rich. Moreover:

\begin{lemma}
Suppose $\mathbf M$ is $\kappa$-rich. Then each $\kappa$-isolated $p\in\St_x(A)$ is realized in~$\mathbf M$.
\end{lemma}
\begin{proof}
Let $p\in\St_{x,y}(A)$ be $\kappa$-isolated, and inductively assume that all $\kappa$-isolated types in $\St_x(A')$ ($A'\subseteq M$) and in $\St_y(A)$ are realized in $\mathbf M$.
Take a $\abs{A}^+$-saturated and strongly $\abs{A}^+$-homogeneous elementary extension $\mathbf M^*$ of $\mathbf M$ and~$bc\in M^*_{x,y}$ realizing $p$. Then $\tp(c|A)$ is $\kappa$-isolated
by Lemma~\ref{lem:I--IV}(iii), so we obtain a $c'\in M_y$ with $c\equiv_A c'$. Take $b'\in M^*_x$ with $bc\equiv_A b'c'$.
Then $\tp(b'|Ac')$ is $\kappa$-isolated by Lem\-ma~\ref{lem:V}, so we get $b''\in M_x$ with $b''\equiv_{Ac'}b'$.
Then $b''c'$ realizes~$p$. 
\end{proof}

\subsection*{The relation $\equiv_\kappa$}
Let $\mathbf N$ be an $\mathcal L$-structure. We define $\mathbf M \equiv_\kappa \mathbf N$ to mean
that the collection of all partial isomorphisms from $\mathbf M$ to $\mathbf N$ whose domains are small
is a back-and-forth system from $\mathbf M$ to $\mathbf N$ (cf.~[ADH, B.5.1, B.5.2]).
In this case, each such partial isomorphism   is an elementary map (see the proof of [ADH, B.5.4]).
Note that $\mathbf M\equiv_{\aleph_0}\mathbf N$ iff
 $\mathbf M\equiv_{\operatorname{bf}}\mathbf N$.
 To explain the connection between $\equiv_\kappa$ and $\infty\kappa$-equivalence (cf.~\cite[Chapter~II]{Kueker}),
call a    collection $\Gamma$ of partial isomorphisms from $\mathbf M$ to $\mathbf N$ 
a {\it $\kappa$-back-and-forth system from~$\mathbf M$ to $\mathbf N$}\/ if $\Gamma\ne\emptyset$ and 
\begin{list}{}{\leftmargin=3.5em}
\item[(``Forth'')] for each $\gamma \in  \Gamma$ and small $D\subseteq M$  there is a $\gamma' \in  \Gamma$ extending
$\gamma$ such that~$D\subseteq  \operatorname{domain}(\gamma')$;
\item[(``Back'')] for each $\gamma \in  \Gamma$ and  small $E\subseteq N$ there is a $\gamma' \in  \Gamma$  extending
$\gamma$ such that~$E \subseteq  \operatorname{codomain}(\gamma')$.
\end{list}
Thus every $\kappa$-back-and-forth system from $\mathbf M$ to $\mathbf N$ is in particular
a back-and-forth system from $\mathbf M$ to $\mathbf N$.
With this terminology we have (cf.~\cite[Lemma~5.3.4]{Dickmann}):

\begin{lemma}
If $\mathbf M\equiv_\kappa\mathbf N$, then the collection of all partial isomorphisms from~$\mathbf M$ to $\mathbf N$ with small domains is a $\kappa$-back-and-forth system from $\mathbf M$ to $\mathbf N$.
\end{lemma}
\begin{proof}
The union of an increasing sequence of partial isomorphisms from $\mathbf M$ to $\mathbf N$ with small domains, whose   index set is small, is also
a partial isomorphism from~$\mathbf M$ to~$\mathbf N$ with small domain. Using this the lemma follows easily.
\end{proof}

\noindent
By Karp's theorem (see
\cite[Theorem~2.1(a)]{Kueker}) we have $\mathbf M\equiv_{\infty\kappa}\mathbf N$ iff there is a  $\kappa$-back-and-forth system from $\mathbf M$ to $\mathbf N$. Thus  $\mathbf M\equiv_\kappa\mathbf N \Rightarrow \mathbf M\equiv_{\infty\kappa}\mathbf N$.
Note that whereas clearly $\mathbf M\equiv_{\infty\kappa}\mathbf M$, we may have $\mathbf M\not\equiv_\kappa \mathbf M$ if $\abs{M}$ is ``too small'' compared to $\kappa$. (Take $\kappa=\aleph_0$ and consider~$\mathbf M=(\Q;\le)$ and a partial isomorphism~$\Q\to \Q^>$.)
Our interest in~$\equiv_\kappa$ stems from:

\begin{lemma}\label{lem:realizing kappa-isol}
Suppose $A\subseteq N$,  $\mathbf M_A \equiv \mathbf N_A$, and $\mathbf M\equiv_\kappa\mathbf N$.
Let $p\in \St_x(A)$ be isolated over a small $A_0\subseteq A$. Then $p$  is 
realized $\mathbf M$ iff it is realized in $\mathbf N$.
\end{lemma}
\begin{proof}
Let  $b\in M_x$ realize $p$. Since $\mathbf M_{A_0} \equiv \mathbf N_{A_0}$,
the identity on $A_0$ is a partial isomorphism from $\mathbf M$ to~$\mathbf N$.
Hence from $\mathbf M\equiv_\kappa\mathbf N$ we obtain $c\in N_x$ such that~$\tp(b|A_0)=\tp(c|A_0)$.
This yields~$\tp(b|A)=\tp(c|A)$, 
since~$\mathbf M_A\equiv\mathbf N_A$ and $p$ is isolated by~$p|_{A_0}=\tp(b|A_0)$.
\end{proof}

\noindent
If $B\supseteq A$, then we say that $B$ is {\it $\kappa$-atomic over $A$}\/ if for all $x$ and $b\in B_x$, the type~$\tp_x(b|A)$  is $\kappa$-isolated. 

\begin{lemma}
Suppose $B\supseteq A$ is $\kappa$-atomic over $A$ and $C\subseteq B$ is small. Then~$B$ is $\kappa$-atomic over $AC$.
\end{lemma}
\begin{proof}
For each $x$ and $b\in B_x$,  $\tp(bC|A)$ is $\kappa$-isolated, so $\tp_x(b|AC)$ is $\kappa$-isolated by Lemma~\ref{lem:V}.
\end{proof}

\noindent
We also say that $\mathbf M$ is {\it $\kappa$-atomic over $A$}\/  if its underlying set is $\kappa$-atomic over $A$,
and instead of ``$\mathbf M$ is $\kappa$-atomic over $\emptyset$'' we just say ``$\mathbf M$ is $\kappa$-atomic''.
Thus $\mathbf M$ is $\kappa$-atomic over $A$ iff $\mathbf M_A$ is $\kappa$-atomic, and
by the previous lemma, if $\mathbf M$ is $\kappa$-atomic and $\abs{A}<\kappa$, then $\mathbf M$ is $\kappa$-atomic over $A$.

\begin{lemma}\label{lem:atomic and rich}
Suppose   $\mathbf M$ and $\mathbf N$ are both $\kappa$-atomic and $\kappa$-rich, and $\mathbf M\equiv\mathbf N$. Then~${\mathbf M\equiv_\kappa\mathbf N}$.
\end{lemma}
\begin{proof}
Suppose  $A\subseteq N$ is small and $\mathbf M_A\equiv\mathbf N_A$, and let $b\in M$.
Then $\mathbf M$ is $\kappa$-atomic over $A$, so
 $\tp(b|A)$ is $\kappa$-isolated and thus
also realized in $\mathbf N$ since $\mathbf N$ is $\kappa$-rich.
\end{proof}

%\begin{lemma}\marginpar{needed?}
%Suppose $A\subseteq N$, $A$ is small,   $\mathbf M\equiv_\kappa\mathbf N$, and $\mathbf M_A\equiv\mathbf N_A$. Then $\mathbf M_A\equiv_\kappa\mathbf N_A$.
%\end{lemma}

\subsection*{$\kappa$-constructible structures}
In the rest of this appendix $\alpha$, $\beta$, $\gamma$, $\delta$, $\varepsilon$, $\lambda$, $\mu$, $\nu$ range over ordinals.
Let~$(a_\alpha)_{\alpha<\lambda}$ be a sequence of elements of~$M$. As in Appendix~\ref{app:cons}
we let $A_{<\alpha}=A\cup\{a_\beta : \beta<\alpha\}$. 
Let also $(A_\alpha)$ be a sequence of subsets of $M$ where~$A_\alpha\subseteq A_{<\alpha}$ for each~$\alpha<\lambda$.
We call~$(a_\alpha,A_\alpha)$  a {\it $\kappa$-construction over~$A$}\/~(in~$\mathbf M$)  if 
 $\operatorname{tp}_v(a_\alpha|A_{<\alpha})$  is $\kappa$-isolated over $A_\alpha$, for each~$\alpha < \lambda$.
The following is obvious:

\begin{lemma}\label{lem:constr over A<beta}
Let $(a_\alpha,A_\alpha)_{\alpha<\lambda}$  be a  $\kappa$-construction over $A$. Then for each~$\beta<\lambda$,
 % setting~$A_\alpha':=A_\alpha$ for $\alpha\ge \beta$ and~$A_\alpha':=A_{<\beta}$ for $\alpha<\beta$,
$(a_\alpha,A_\alpha)_{\beta\le \alpha<\lambda}$ 
 is  a $\kappa$-construction over $A_{<\beta}$. 
 \end{lemma}

\noindent
If~$A\subseteq B$, then a {\it $\kappa$-construction of~$B$ over $A$}\/~(in $\mathbf M$) 
is a $\kappa$-construction as above with~$A_{<\lambda}=B$;
we say that~$B$ is {\it $\kappa$-constructible over $A$}\/  (in~$\mathbf M$) if there is a $\kappa$-construction of~$B$ over~$A$.
If $A=\emptyset$ then we omit ``over $A$''; e.g., by a $\kappa$-construction (of $B$) we mean a $\kappa$-construction (of $B$) over $\emptyset$.

\begin{remarks}
 A $\kappa$-construction of $B$ over $A$ remains a $\kappa_1$-construction of $B$ over $A$ for each regular cardinal $\kappa_1\ge\kappa$. 
 If $(a_\alpha,A_\alpha)$ is an $\aleph_0$-construction of~$B$ over $A$, then $(a_\alpha)$ is a construction of $B$ over $A$ as defined in Appendix~\ref{app:cons}; conversely, every   construction    of $B$ over $A$ arises this way from an $\aleph_0$-construction of~$B$ over $A$. 
 \end{remarks}

 \noindent
 Given a $\kappa$-construction $(a_\alpha,A_\alpha)$ of $B$ over~$A$, the
 next lemma allows us to arrange~$(a_\alpha)$ to be  injective:
 
\begin{lemma}
There is a $\mu$ and a strictly increasing 
function $\gamma\mapsto \alpha(\gamma)\colon \mu\to \lambda$
such that  the subsequence
$\big(a_{\alpha(\gamma)}\big)_{\gamma<\mu}$ of $(a_\alpha)_{\alpha<\lambda}$ is injective with the same image, and
$\big\{a_{\alpha}: \alpha< \alpha(\nu)\big\}=\big\{a_{\alpha(\gamma)}: \gamma< \nu\big\}$ for each $\nu<\mu$.
\end{lemma}
\begin{proof}
Assign to each $b\in B:=\{a_{\alpha}:\, \alpha< \lambda\}$ the least $\alpha<\lambda$ such that $a_{\alpha}=b$, and call this 
$\alpha(b)$.  This yields a well-ordered subset $\alpha(B)$ of $\gamma$, so we have a unique ordinal $\nu$ and strictly increasing function $\gamma\mapsto \alpha(\gamma)\colon \mu\to \lambda$ whose image is $\alpha(B)$, and this function  has the required properties.
\end{proof}

\noindent 
Given a $\kappa$-construction $(a_\alpha,A_\alpha)$ of $B$ over~$A$, we may clearly also arrange that if~$a_\alpha=a\in A_{<\alpha}$
(so $\tp_v(a_\alpha|A_{<\alpha})$ is isolated by  $v=a$),
then $A_\alpha\subseteq A$. We call a $\kappa$-construction $(a_\alpha,A_\alpha)$ {\it sensible}\/ if it has this property 
and  $(a_\alpha)$ is injective.

\medskip
\noindent 
If $A\subseteq B\subseteq C$ where~$B$ is $\kappa$-constructible over $A$ and~$C$ is $\kappa$-constructible over~$B$, then~$C$ is $\kappa$-constructible over $A$. %(Transitivity of $\kappa$-constructibility.)  
Moreover:

\begin{lemma}\label{lem:cont}
Suppose $(B_\alpha)_{\alpha<\lambda}$ is an increasing  sequence of subsets of~$B$  such that
$B=\bigcup_{\alpha<\lambda} B_\alpha$ and
 $B_{\alpha}$ is $\kappa$-con\-struc\-tible over~$\bigcup_{\beta<\alpha}B_\beta$, for each $\alpha<\lambda$.
Then~$B$ is $\kappa$-constructible.
\end{lemma}
\begin{proof}
For each   $\alpha<\lambda$ take an ordinal
$\gamma(\alpha)$ and a~$\kappa$-con\-struc\-tion~$(a_\gamma^\alpha,A_\delta^\alpha)_{\delta<\gamma(\alpha)}$
of $B_{\alpha}$ over $\bigcup_{\beta<\alpha}B_\beta$. Consider $S:=\big\{ (\alpha,\delta):\alpha<\lambda,\, \delta<\gamma(\alpha)\big\}$,
ordered  lexicographically. Then $S$ is well-ordered, so have a unique   $\nu$  and a strictly increasing bijection~$\mu\mapsto \big(\alpha(\mu),\delta(\mu)\big)\colon\nu\to S$.
Then   $(a_{\delta(\mu)}^{\alpha(\mu)},A_{\delta(\mu)}^{\alpha(\mu)})_{\mu<\nu}$  is a $\kappa$-construction of~$B$.
\end{proof}

\noindent
The next fact generalizes Lemma~\ref{lem:constr=>atomic}, with a similar proof:

\begin{prop}\label{prop:kappa-atomic}
If $B\supseteq A$ is $\kappa$-constructible over $A$, then $B$ is $\kappa$-atomic over~$A$.
\end{prop}
\begin{proof}
Let~$(a_\alpha)_{\alpha<\lambda}$ be a $\kappa$-construction of $B$ over $A$.
By   induction on $\alpha\leq\lambda$ we show that 
for all $x$ and~$b\in (A_{<\alpha})_x$, the type $\operatorname{tp}(b|A)$  is $\kappa$-isolated.
This is clear for~${\alpha=0}$ by Lemma~\ref{lem:I--IV}(i), since~${A_{<0}=A}$. Suppose~$0<\alpha\leq\lambda$, and the claim holds
for all $\beta<\alpha$ in place of $\alpha$.
If $\alpha$ is a limit, then the claim holds obviously.   So suppose $\alpha=\beta+1$ is a successor. 
By  Lemma~\ref{lem:I--IV}(ii) we can reduce to the case where~$m\ge 1$ and $b_1,\dots,b_{m-1}\in A_{<\beta}$, $b_m=a_{\beta}$.
Let~$\Phi(v)$ be a small set of $\mathcal L_{A_{<\beta}}$-formulas isolating~$\operatorname{tp}_v(a_{\beta}|A_{<\beta})$.
Then the small set of $\mathcal L_{A_{<\beta}}$-formulas 
$$\{ x_1=b_1,\dots, x_{m-1}=b_{m-1}\}\cup \Phi(x_m)$$
isolates $\operatorname{tp}_x(b|A_{<\beta})$. Then $\operatorname{tp}(b|A)$  is isolated by the inductive hypothesis and 
Corollary~\ref{cor:transitivity of kappa-isolation}.
\end{proof}

\begin{cor}\label{cor:kappa-atomic}
Let  $(a_\alpha,A_\alpha)_{\alpha<\lambda}$  be a $\kappa$-construction of $B$ over $A$ in $\mathbf M$ 
and suppose~$C\subseteq B$ is small. Then there are $A_\alpha'\subseteq B$ \textup{(}$\alpha<\lambda$\textup{)} such that 
$(a_\alpha,A_\alpha')$ is a $\kappa$-construction of $B$ over $A C$.
\end{cor}
\begin{proof}
Let $\beta<\gamma$.
Then  $(a_\alpha, A_\alpha)_{\beta\le \alpha<\lambda}$   is a $\kappa$-construction of~$B$ over $A_{<\beta}$, by 
Lem\-ma~\ref{lem:constr over A<beta},
so by  Proposition~\ref{prop:kappa-atomic},   $\tp(a_\beta C|A_{<\beta})$ is $\kappa$-isolated.
Hence $\tp(a_\beta|A_{<\beta}C)$ is $\kappa$-isolated by Lemma~\ref{lem:V}.
It remains to note that $A_{<\beta}C=(AC)_{<\beta}$.
\end{proof}

\noindent
Next a generalization of Lemma~\ref{lem:constructiblemap}:

\begin{lemma}\label{lem:kappaconstructiblemap} Suppose $B\supseteq A$ is $\kappa$-constructible over $A$, and let $f\colon A\to N$  be an elementary map into an $\mathcal L$-structure $\mathbf N$ with $\mathbf M\equiv_\kappa\mathbf N$. Then $f$ extends to an elementary map $B\to N$ into $\mathbf{N}$.
\end{lemma} 
\begin{proof}
The proof of similar to that of Lemma~\ref{lem:constructiblemap}.
Let $(a_\alpha, A_\alpha)_{\alpha<\lambda}$ be a $\kappa$-con\-struction of $B$ over $A$. By induction on $\beta\leq \lambda$ we construct an extension of $f$ to an elementary map $f_\beta\colon A_{<\beta}\to N$
such that~$f_\beta$ extends~$f_\alpha$ whenever $\alpha<\beta\le \lambda$.
In the case $\beta=0$ or $0<\beta\le\lambda$ is a  limit ordinal, we argue as in the proof of
Lemma~\ref{lem:constructiblemap}.  Suppose $\beta=\alpha+1$.
Then~$A_{<\beta}=A_{<\alpha}\cup\{a_\alpha\}$, where
we may assume~$a_\alpha\notin A_{<\alpha}$.
Now $p:=\operatorname{tp}_v(a_\alpha|A_{<\alpha})$ is $\kappa$-isolated (over $A_\alpha$), and $f_\alpha$ is elementary and $\mathbf M\equiv_\kappa\mathbf N$. Thus $f_\alpha(p)$
is realized in $\mathbf N$ by Lemma~\ref{lem:realizing kappa-isol}.
Let $b\in N$ realize $f_\beta(p)$ in~$\mathbf N$, and extend $f_\alpha$ to $f_\beta\colon A_{<\beta}\to N$  
by~$f_\beta(a_\beta):=b$; then $f_\beta$ is elementary.
\end{proof}

\noindent
We say that $\mathbf M$ is {\it $\kappa$-constructible over $A$}\/  if its underlying set~$M$ is $\kappa$-con\-structible over $A$.
  Instead of ``$\kappa$-constructible over $\emptyset$'' we also just say   ``$\kappa$-con\-struc\-tible''. 
By the previous lemma, if $\mathbf M\equiv_\kappa\mathbf N$  are $\kappa$-constructible,
then there are elementary embeddings $\mathbf M\to\mathbf N$ and $\mathbf N\to\mathbf M$. Theorem~\ref{thm:RS general}
below strengthens this fact. 
 
\subsection*{Sufficiency}
Suppose $B\supseteq A$, and
let $(a_\alpha,A_\alpha)_{\alpha<\lambda}$  be a sensible  $\kappa$-con\-struc\-tion of~$B$ over $A$.

\begin{definition}
We call $C\subseteq B$  {\it sufficient}\/ (tacitly: for $(a_\alpha,A_\alpha)$ in $\mathbf M$) if for all~$\alpha<\lambda$ with $a_\alpha\in C$ we have~$A_\alpha\subseteq A\cup C$. 
\end{definition}

\noindent
Clearly, each subset of  $A$ is sufficient (due to the sensibleness of $(a_\alpha,A_\alpha)$), and so is
each~$A_{<\beta}$ with~$\beta\leq\lambda$.
 If~$(C_i)_{i\in I}$ is a family of sufficient subsets of
$M$, then~$\bigcup_{i\in I}C_i$ and~$\bigcap_{i\in I} C_i$ are sufficient. Moreover:

\begin{lemma}\label{lem:extend small to sufficient}
Each small subset of $B$   is contained in a sufficient small subset of~$B$.
\end{lemma}
\begin{proof}
By induction on $\alpha\leq \lambda$ we show: every  small subset $F$ of $A_{<\alpha}$   is contained in
a   sufficient small subset $C$ of $M$. For $\alpha=0$, this holds with~$C:=F\subseteq A$, and the case where $\alpha$ is a nonzero limit ordinal
is obvious, using  the regularity of $\kappa$.
Suppose~$\alpha=\beta+1$. Let $F\subseteq A_{<\alpha}= A_{<\beta}\cup\{a_\beta\}$ be of size~$<\kappa$, and set~$F':=F\setminus\{a_\beta\}\subseteq A_{<\beta}$.
The inductive hypothesis yields a   sufficient small~$C\supseteq F'\cup C_\beta$. Then $C\cup\{a_\beta\}$ is sufficient and contains~$F$. 
\end{proof}

%\begin{lemma}
%Suppose $C\subseteq B$ is sufficient and small. Then $\tp(C|A)$ is $\kappa$-isolated.
%\end{lemma}
%\begin{proof}
%
%\end{proof}

%\begin{proof}
%Take a sensible $\kappa$-construction $(a_\alpha,A_\alpha)$  of $B$ over $A$.  Then for every~${b\in B_x}$, Lemma~\ref{lem:extend small to sufficient} yields a sufficient small  $C\subseteq B$ with $b\in C_x$, and thus~$\tp(b|A)$ is $\kappa$-isolated by the previous lemma.
%\end{proof}

\noindent
Let now $\lambda'$ be an ordinal and~$(a_\beta,A_\beta)_{\beta<\lambda'}$ be a $\kappa$-construction of $B$ over~$A$.
The next lemma allows us to reindex  $(a_\beta,A_\beta)$.

\begin{lemma}\label{lem:reshuffle}
Let  $\alpha\mapsto \alpha'\colon\lambda\to\lambda'$ be a bijection
  such that $$A_{\alpha'}\subseteq A'_{<\alpha'}:=A\cup\{ a_{\gamma'}:\gamma<\alpha \}\quad\text{ for each $\alpha<\lambda$.}$$
Then~$(a_{\alpha'},A_{\alpha'})_{\alpha<\lambda}$ is a $\kappa$-construction of $B$ over $A$. 
\end{lemma}
\begin{proof}
Let $\alpha<\lambda$. For $\beta\le\lambda'$ put
$$D_\beta:=A\cup A_{\alpha'}\cup\{a_{\gamma'}:\gamma<\alpha,\ \gamma'<\beta\}.$$
For $\beta=\lambda'$ we have
$D_\beta=A\cup A_{\alpha'}\cup\{a_{\gamma'}:\gamma<\alpha\}=A'_{<\alpha'}$. It thus suffices to show:

\claim{$\tp(a_{\alpha'}|D_\beta)$ is $\kappa$-isolated over $A_{\alpha'}$.}

\noindent
We proceed by transfinite induction on $\beta$. If $\beta$ is a limit, then the claim follows from the inductive
hypothesis and Lemma~\ref{lem:VIII}.
If $\beta\le\alpha'+1$, then $D_\beta\subseteq A_{<\alpha'}$, and since $\tp(a_{\alpha'}|A_{<\alpha'})$ is $\kappa$-isolated over~$A_{\alpha'}$, so is $\tp(a_{\alpha'}|D_\beta)$. 
It thus remains to treat the case $\beta=\delta+1$ where $\alpha'<\delta<\lambda$.
If $D_\beta=D_\delta$, then we are done by inductive hypothesis, so suppose otherwise; then 
$D_\beta=D_\delta\cup\{a_\delta\}$ where $\delta=\gamma'$ with $\gamma<\alpha$.
By hypothesis of the lemma $A_\delta\subseteq A'_{<\delta}$ and thus
$$A_\delta\subseteq A'_{<\delta}\cap A_{<\delta}=A\cup\{ a_{\varepsilon'}:\varepsilon<\gamma,\ \varepsilon'<\delta\}
\subseteq D_\delta.$$
Now $\tp(a_{\delta}|A_{<\delta})$ is $\kappa$-isolated over $A_{\delta}$ and hence over $D_\delta$,
and $a_{\alpha'}D_\delta \subseteq A_{<\delta}$,
hence~$\tp(a_{\delta}|a_{\alpha'}D_\delta)$ is also $\kappa$-isolated over $D_{\delta}$. 
By inductive hypothesis $\tp(a_{\alpha'}|D_\delta)$ is $\kappa$-isolated over $A_{\alpha'}$.
Thus $\tp(a_{\alpha'}|a_\delta D_\delta)=\tp(a_{\alpha'}|D_\beta)$ is $\kappa$-isolated over $A_{\alpha'}$
by Lem\-ma~\ref{lem:VI}.
\end{proof}

\noindent
Let $C\subseteq B$.
Take ordinals $\mu<\lambda$  and a bijection~$\alpha\mapsto\alpha' \colon \lambda\to\lambda'$  
whose restrictions to $\mu$ and $\lambda\setminus\mu$ are strictly increasing
with $C=\{a_{\alpha'}:\alpha<\mu\}$.
We call $(a_{\alpha'},A_{\alpha'})_{\alpha<\lambda}$ the {\it $C$-reshuffling}\/ of $(a_{\beta},A_{\beta})$.

\begin{lemma}\label{lem:C-reshuffle}
Suppose $(a_\beta,A_\beta)$ is sensible and $C$ is sufficient for $(a_\beta,A_\beta)$.
Then the $C$-reshuffling $(a_{\alpha'},A_{\alpha'})$ of $(a_{\beta},A_{\beta})$
is a sensible $\kappa$-construction of $B$ over $A$, and so
$(a_{\alpha'},A_{\alpha'})_{\mu\le\alpha<\lambda}$ is a sensible $\kappa$-construction of $B$ over $AC$.
If $D\subseteq B$   is sufficient for $(a_{\alpha'},A_{\alpha'})_{\mu\le\alpha<\lambda}$, then $CD$ is sufficient for~$(a_{\beta},A_{\beta})$.
\end{lemma}
\begin{proof}
Let $\alpha<\lambda$; we first show:
\begin{equation}\label{eq:C-reshuffle}
A_{\alpha'}\subseteq A\cup\{a_{\varepsilon'}:\varepsilon<\alpha\}.
\end{equation}
To see this let  $a_{\beta}\in A_{\alpha'}\setminus A$  and take $\varepsilon<\lambda$ such that $\beta=\varepsilon'$. We have~$A_{\alpha'}\subseteq A_{<\alpha'}$, hence $\beta<\alpha'$.
 We need to show $\varepsilon<\alpha$.
 This holds trivially if~$\varepsilon<\mu\le\alpha$, and also
 by monotonicity of the restriction of our bijection to $\lambda\setminus\mu$
 when $\mu\le\alpha,\varepsilon$. If 
 $\alpha<\mu$,
 then $a_{\alpha'}\in C$ and so $A_{\alpha'}\subseteq C$, thus   $\varepsilon<\mu$  and hence again~$\varepsilon<\alpha$ by monotonicity.

By \eqref{eq:C-reshuffle} and Lemma~\ref{lem:reshuffle}, 
$(a_{\alpha'},A_{\alpha'})_{\alpha<\lambda}$ is a $\kappa$-construction over $A$, so by Lem\-ma~\ref{lem:constr over A<beta},
$(a_{\alpha'},A_{\alpha'})_{\mu\le\alpha<\lambda}$ is a $\kappa$-construction over~$AC$, which is clearly sensible,
since $(a_\beta,A_\beta)$ is sensible and $C$ is sufficient for~$(a_\beta,A_\beta)$. 

Let now $D\subseteq B$ be sufficient for $(a_{\alpha'},A_{\alpha'})_{\mu\le\alpha<\lambda}$, 
and $a_\beta\in CD$. If 
$a_\beta\in C$, then~$A_\beta\subseteq AC\subseteq ACD$ by sufficiency of $C$.
If $a_\beta\notin C$, so  $\alpha'=\beta$ with $\mu\le\alpha<\lambda$,
then $A_\beta = A_{\alpha'}\subseteq ACD$ by sufficiency of $D$. Hence $CD$ is sufficient for $(a_{\beta},A_{\beta})$.
\end{proof}

\subsection*{The isomorphism theorems}
 For the rest of this appendix   set~${\mathbf M_1=\mathbf M}$, and    let
  $\mathbf M_2$ be another $\mathcal L$-structure.
Here is the isomorphism theorem used in Section~\ref{sec:moderate H-flds}:

\begin{theorem}\label{thm:RS general}
Suppose $\mathbf M_1\equiv_\kappa\mathbf M_2$, and  $\mathbf M_1$, $\mathbf M_2$ both are $\kappa$-constructible.
Then~${\mathbf M_1\cong\mathbf M_2}$.
\end{theorem} 

\noindent
Towards  the proof, we show two   lemmas, for which we assume~$\mathbf M_1\equiv_\kappa\mathbf M_2$.

{\sloppy
\begin{lemma}\label{lem:extend elem map, 1} 
For $i=1,2$ let $(a_{i\alpha},A_{i\alpha})_{\alpha<\lambda_i}$ be 
a sensible $\kappa$-construction of~$B_i$ over $A_i$ in $\mathbf M_i$, and   $C\subseteq B_1$ be small.
Then each surjective elementary map~${A_1\to A_2}$  from~$\mathbf M_1$ into $\mathbf M_2$
extends to a surjective elementary
map~${C_1\to C_2}$ from~$\mathbf M_1$ into~$\mathbf M_2$
where $C_i\subseteq B_i$ is sufficient
for~$i=1,2$ and~${C\subseteq C_1}$.
\end{lemma}}
\begin{proof}
We may arrange $A:=A_1=A_2$ and $(\mathbf M_1)_A\equiv (\mathbf M_2)_A$, and 
we then need to find a surjective elementary map $C_1\to C_2$,
where $C_1$, $C_2$ are as in the conclusion of the lemma, which is the identity on $A$.
For this, by recursion on $n$, for $i=1,2$ we construct increasing sequences 
$(C_{in})$ of small subsets of $B_i$ which are
sufficient for $(a_{i\alpha},A_{i\alpha})$ in $\mathbf M_i$ 
and elementary maps $f_n\colon A  C_{1n}\to M_2$   and
$g_n\colon A  C_{2n}\to M_1$ which are the identity on $A$, such that $C\subseteq C_{10}$ and for each $n$:
\begin{enumerate}
\item $f_n(C_{1n})\subseteq C_{2n}$ and $g_n$ extends $f_n^{-1}\colon Af_n(C_{1n})\to AC_{1n}$,
\item $g_n(C_{2n})\subseteq C_{1,n+1}$ and
$f_{n+1}$ extends $g_n^{-1}\colon Ag_n(C_{2n})\to A_1C_{2n}$. 
\end{enumerate}
%\[
%\begin{tikzcd}[>=Stealth] \ar[d, dotted, -] & \ar[d, dotted, -]\\
% C_{11} \ar[r, "f_1", ->] & f_1(C_{11})    \\
% g_0(C_{20}) \ar[r, "g_0", <-]	\ar[u, "\subseteq", -] & C_{20} \ar[u, "\subseteq", -] \\
%C_{10}\ar[r, "f_0", ->]	\ar[u, "\subseteq", -] 	& f_0(C_{10}) \ar[u, "\subseteq", -] 
%\end{tikzcd}
%\]
To begin, by Lemma~\ref{lem:extend small to sufficient} take a small $C_{10}\subseteq B_1$ which is sufficient for $(a_{1\alpha},A_{1\alpha})$ and contains $C$, and then by Lemma~\ref{lem:kappaconstructiblemap}
an elementary map $f_0\colon AC_{10}\to M_2$ which is the identity on $A$.
Suppose $f_n$ has been obtained already. Then $f_n(C_{1n})$ is small, hence  Lemma~\ref{lem:extend small to sufficient} again
yields a small $C_{2n}\subseteq B_2$ which is sufficient for~$(a_{2\alpha},A_{2\alpha})$ and contains
$f_n(C_{1n})$, and $B_2$ is $\kappa$-constructible over $Af_n(C_{1n})$ by Corollary~\ref{cor:kappa-atomic};
therefore $f_n^{-1}\colon Af_n(C_{1n})\to AC_{1n}$ extends to an elementary map~$g_n\colon AC_{2n}\to M_1$ by Lemma~\ref{lem:kappaconstructiblemap}.
In a symmetric way, given $g_n$, we obtain~$f_{n+1}$. 

Now for $i=1,2$ put $C_i:=A\cup\bigcup_n C_{in}$; then $C_i$ is sufficient for  $(a_{i\alpha},A_{i\alpha})$,
and the common extension of $f_n$ to a map $C_1\to C_2$ is an elementary surjection (whose inverse is
the common extension of the $g_n$).
\end{proof}

\begin{lemma}\label{lem:extend elem map, 2} 
For $i=1,2$ let $(a_{i\beta},A_{i\beta})_{\beta<\lambda_i'}$ be 
a sensible $\kappa$-construction over~$A_i$ in $\mathbf M_i$ and 
$C_i\supseteq A_i$ be sufficient for $(a_{i\beta},A_{i\beta})$ in $\mathbf M_i$.
Let $f\colon C_1\to C_2$ be a surjective elementary map  and $\gamma<\lambda_1'$.
Then $f$ extends to a surjective elementary
map $D_1\to D_2$ where~$D_i$ is sufficient
for~$(a_{i\beta},A_{i\beta})$ for $i=1,2$ and $a_{1\gamma}\in D_1$.
\end{lemma}
\begin{proof}
We may assume $a_{1\gamma}\notin C_1$.
For $i=1,2$
let $(a_{i\alpha'},A_{i\alpha'})_{\alpha<\lambda_i}$ be the $C_i$-reshuffling of $(a_{i\beta},A_{i\beta})$
and $\mu_i<\lambda_i$
with $C_i=\{ a_{i\alpha'}:\alpha<\mu_i\}$, 
so $(a_{i\alpha'},A_{i\alpha'})_{\mu_i\le\alpha<\lambda_i}$ is a sensible $\kappa$-construction over
$C_i$ in $\mathbf M_i$, by Lemma~\ref{lem:C-reshuffle}.
Now 
Lemma~\ref{lem:extend elem map, 1} %(in the case $A_i=C_i$ for $i=1,2$) 
yields  an extension of $f$ to a surjective elementary
map $D_1\to D_2$ where $D_i$ is sufficient
for~$(a_{i\alpha'},A_{i\alpha'})_{\mu_i\le\alpha<\lambda_i}$  ($i=1,2$)
and $a_{1\gamma}\in D_1$.
By Lemma~\ref{lem:C-reshuffle},  $D_i$ is sufficient for $(a_{i\beta},A_{i\beta})$, for $i=1,2$.
\end{proof}

\begin{proof}[Proof of Theorem~\ref{thm:RS general}]
For $i=1,2$ let $(a_{i\beta}, A_{i\beta})$ be a sensible $\kappa$-construction of~$M_i$  (in $\mathbf M_i$). Let $f\colon C_1\to C_2$ be a surjective elementary map where
$C_i\subseteq M_i$ is sufficient for~$(a_{i\beta},A_{i\beta})$ in $\mathbf M_i$, for $i=1,2$. (The empty map, with~${C_1=C_2=\emptyset}$, is such a map.) By Zorn we can assume~$f$ to be maximal. We claim that then~$C_i=M_i$ for $i=1,2$;
by symmetry it is enough to show here~$C_1=M_1$. If~$C_1\ne M_1$, then~$a_{1\gamma}\notin C_1$ for some $\gamma<\lambda_1$, and 
Lemma~\ref{lem:extend elem map, 2} (with $A_1=A_2=\emptyset$) yields the desired contradiction.
\end{proof}
  
\noindent
Combining Theorem~\ref{thm:RS general} with Lemma~\ref{lem:atomic and rich} and Proposition~\ref{prop:kappa-atomic}  we obtain 
the theorem used in Sections~\ref{sec:ordered sets} and~\ref{sec:moderate oags and ofields}:

\begin{theorem}[Ressayre-Shelah]\label{thm:RS}
Suppose $\mathbf M_1\equiv\mathbf M_2$, and   both $\mathbf M_1$, $\mathbf M_2$ are $\kappa$-con\-structible
and $\kappa$-rich.
Then $\mathbf M_1\cong\mathbf M_2$.
\end{theorem}

\noindent
Since $\mathbf M$ is $\aleph_0$-constructible iff it is constructible in the sense of Appendix~\ref{app:cons},
the case $\kappa=\aleph_0$ of Theorem~\ref{thm:RS} implies the classical version of Ressayre's theorem:
Theorem~\ref{thm:Ressayre}.

%\addcontentsline{References}
\let\oldaddcontentsline\addcontentsline% Store \addcontentsline
\renewcommand{\addcontentsline}[3]{\oldaddcontentsline{toc}{section}{References}}

\def\printremarkbeforebib{\bigskip\hskip1em The citation [ADH] refers to the book \\

\hskip1em\parbox{\templinewidth}{
{\sc M. Aschenbrenner, L. van den Dries, J. van der Hoeven,}
\textit{Asymptotic Differential Algebra and Model Theory of Transseries,} Annals of Mathematics Studies, vol.~195, Princeton University Press, Princeton, NJ, 2017.
}

\bigskip

}

\bibliographystyle{amsplain}

\end{document}